\documentclass[12pt, reqno]{amsart}

\usepackage[hmargin=.845in,vmargin=.80in]{geometry} 

\usepackage{amssymb,upref}
\usepackage{amsmath, amsthm}
\usepackage{enumerate, graphicx}
\usepackage{relsize, mathrsfs, upgreek}

\usepackage{color}

\theoremstyle{plain}

\newtheorem{thm}{Theorem}[section]
\newtheorem{lem}[thm]{Lemma}
\newtheorem{coro}[thm]{Corollary}
\newtheorem{prop}[thm]{Proposition}

\theoremstyle{remark}

\newtheorem{remark}[thm]{Remark}
\numberwithin{equation}{section}

\def\Xint#1{\mathchoice
{\XXint\displaystyle\textstyle{#1}}%
{\XXint\textstyle\scriptstyle{#1}}%
{\XXint\scriptstyle\scriptscriptstyle{#1}}%
{\XXint\scriptscriptstyle\scriptscriptstyle{#1}}%
\!\int}
\def\XXint#1#2#3{{\setbox0=\hbox{$#1{#2#3}{\int}$ }
\vcenter{\hbox{$#2#3$ }}\kern-.6\wd0}}

\def\dashint{\Xint-}

\newcommand{\bee}{\begin{equation}}
\newcommand{\eee}{\end{equation}}
\newcommand{\be}{\begin{equation*}}
\newcommand{\ee}{\end{equation*}}

\newcommand{\eps}{\varepsilon}

\newcommand{\epss}{\epsilon}

\newcommand{\f}{\varphi}

\newcommand{\na}{\mathbb{N}}
\newcommand{\re}{\mathbb{R}}
\newcommand{\rn}{\mathbb{R}^n}

\newcommand{\supp}[1]{{\rm supp}(#1)}

\newcommand{\tr}{\operatorname{Trace}}

\DeclareMathOperator{\osc}{osc}

\usepackage[colorlinks=true,linkcolor=blue,citecolor=blue,urlcolor=blue]{hyperref}
\begin{document}
\thanks{Partially supported by Simons Foundation grant MPS-TSM-00007229}

\address{Diego Maldonado, Kansas State University, Department of Mathematics. 138 Cardwell Hall, Manhattan, KS-66506, USA.} \email{dmaldona@ksu.edu}

\title[Failure of interior gradient estimates]{Failure of interior gradient estimates for the linearized Monge--Amp\`ere equation in dimensions three and higher}
\author{Diego Maldonado}
\date{}

\begin{abstract}
We prove that interior gradient estimates for the homogeneous linearized Monge--Amp\`ere equation fail in every dimension $n\ge3$ under two-sided bounds on the Monge--Amp\`ere density. More precisely, we construct smooth strictly convex functions $\f_j$ satisfying $0<\lambda_n\le\det D^2\f_j\le\Lambda_n$ and smooth solutions $u_j$ of $L_{\f_j}u_j=0$ on $\rn$. Writing $S_{j,\theta}:=S_{\f_j}(0,\theta)$ for $0<\theta\le1$, we have $B_1\subset S_{j,1}\subset B_{\sqrt3}$ for every $j$ and $\lim_{j\to\infty}\|\nabla u_j\|_{L^\infty(S_{j,\theta})}/\osc_{S_{j,1}}u_j=\infty$ for every $0<\theta<1$. We also prove that the interior H\"older estimate of Caffarelli and Guti\'errez fails with exponent $\beta$ for every $1/2<\beta\le1$ if $n=3$ and every $0<\beta\le1$ if $n\ge4$, under explicit bounds on the Monge--Amp\`ere density in terms of $\beta$. Consequently, for densities between $\lambda$ and $\Lambda$ with $\lambda$ small and $\Lambda$ large, the H\"older exponent in that estimate is at most $1/2+C(\lambda^{1/2}+\Lambda^{-1/2})$ if $n=3$ and at most $C_n(\lambda^{1/4}+\Lambda^{-1/4})$ if $n\ge4$.
\end{abstract}

\maketitle
\vspace{-12pt}
\setlength{\abovedisplayskip}{3pt plus 1pt minus 1.5pt}
\setlength{\belowdisplayskip}{3pt plus 1pt minus 1.5pt}
\setlength{\abovedisplayshortskip}{1pt plus 1pt}
\setlength{\belowdisplayshortskip}{3pt plus 1pt minus 1pt}

\section{Introduction and Main Results}
Let $n\ge2$ be an integer and let $\Omega\subset\rn$ be open and convex with $0\in\Omega$. Suppose $\f\in C^\infty(\Omega)$ satisfies $D^2\f>0$, $\f(0)=0$, and $\nabla\f(0)=0$. Put $g_\f:=\det D^2\f$ and define $L_\f$ on $C^2(\Omega)$ by
\begin{equation}\label{newP}
 L_\f u:=g_\f\,\tr((D^2\f)^{-1}D^2u).
\end{equation}
For $0<\theta\le1$ write $S_\theta:=S_\f(0,\theta)=\{X\in\Omega:\f(X)<\theta\}$. Let $B_r:=\{X\in\rn:|X|<r\}$ for $r>0$ and write $\osc_U v:=\sup_U v-\inf_U v$ for a bounded function $v$ on a nonempty set $U\subset\rn$. Suppose
\begin{equation}\label{hyp}
 B_1\subset S_1\subset B_{\sqrt n},\quad \overline S_1\subset\Omega,\quad\text{and}\quad
 0<\lambda\le\det D^2\f\le\Lambda<\infty\quad\text{in }S_1 .
\end{equation}
In \cite[Theorem~5]{cg}, L. A. Caffarelli and C. E. Guti\'errez proved a Harnack inequality for nonnegative solutions of $L_\f u=0$ on sections of $\f$. Under \eqref{hyp}, the constant in this Harnack inequality depends only on $n$, $\lambda$, and $\Lambda$. Consequently, there exist $\alpha\in(0,1)$ and $C>0$, depending only on $n$, $\lambda$, and $\Lambda$, such that
\begin{equation}\label{cgholder}
 |u(X)-u(Y)|\le C|X-Y|^\alpha\osc_{S_1}u\qquad\forall\,X,Y\in B_{1/2}
\end{equation}
for every $u\in C^2(S_1)\cap L^\infty(S_1)$ satisfying $L_\f u=0$ in $S_1$.

In dimension two, the H\"older estimate \eqref{cgholder} improves to an interior $C^{1,\alpha_0}$ estimate. Indeed, in \cite[Theorem~1.1, (1.3)]{wz}, L. Wang and B. Zhou proved that if $n=2$, \eqref{hyp} holds, $u\in C^\infty(S_1)\cap L^\infty(S_1)$, and $L_\f u=0$ in $S_1$, then for every $0<\theta<1$ there exist $\alpha_0\in(0,1)$ and $C>0$ depending only on $\lambda,\Lambda,\theta$ such that
\begin{equation}\label{wzbound}
 \|\nabla u\|_{C^{0,\alpha_0}(S_\theta)}\le C\osc_{S_1}u .
\end{equation}
In view of the planar estimate \eqref{wzbound}, we consider the weaker estimate
\begin{equation}\label{weak}
 \|\nabla u\|_{L^\infty(S_\theta)}\le C(n,\lambda,\Lambda,\theta)\osc_{S_1}u
 \qquad\forall\,0<\theta<1
\end{equation}
in dimensions $n\ge3$ under \eqref{hyp} for all $u\in C^2(S_1)\cap L^\infty(S_1)$ satisfying $L_\f u=0$ in $S_1$. The purpose of this article is to prove that \eqref{weak} fails for every $n\ge3$, even for smooth solutions on $\rn$.

\begin{thm}\label{main}
Let $n\ge3$ be an integer. Then there exist $0<\lambda_n\le\Lambda_n<\infty$, strictly convex functions $\f_j\in C^\infty(\rn)$, and functions $u_j\in C^\infty(\rn)$ such that, for every $j\in\na$,
\begin{equation}\label{normal}
 \f_j(0)=0\quad\text{and}\quad\nabla\f_j(0)=0 .
\end{equation}
Writing $S_{j,\theta}:=S_{\f_j}(0,\theta)=\{X\in\rn:\f_j(X)<\theta\}$ for $0<\theta\le1$, we have
\begin{equation}\label{sandwich}
 B_1\subset S_{j,1}\subset B_{\sqrt3}\quad\text{and}\quad 0<\osc_{S_{j,1}}u_j
\end{equation}
and
\begin{equation}\label{equation}
 \lambda_n\le\det D^2\f_j\le\Lambda_n\quad\text{and}\quad L_{\f_j}u_j=0\qquad\text{in }\rn .
\end{equation}
Moreover,
\begin{equation}\label{failure}
 \lim_{j\to\infty}\frac{\|\nabla u_j\|_{L^\infty(S_{j,\theta})}}{\osc_{S_{j,1}}u_j}=\infty\qquad\forall\,0<\theta<1 .
\end{equation}
\end{thm}

Our second result concerns the exponent $\alpha$ in \eqref{cgholder}. For every $1/2<\beta\le1$ if $n=3$ and every $0<\beta\le1$ if $n\ge4$, there are density bounds $\lambda$ and $\Lambda$, depending on $\beta$, under which \eqref{cgholder} fails with $\alpha=\beta$. For $0<\beta\le1$ and $v:U\to\re$ on an open set $U\subset\rn$ write
\[
 [v]_{C^{0,\beta}(U)}:=\sup_{\substack{X,Y\in U\\X\ne Y}}\frac{|v(X)-v(Y)|}{|X-Y|^\beta}.
\]

\begin{thm}\label{everybeta}
Let $n\ge3$ be an integer and suppose that
\begin{equation}\label{betarange}
 \tfrac12<\beta\le1\quad\text{if }n=3
 \qquad\text{and}\qquad 0<\beta\le1\quad\text{if }n\ge4 .
\end{equation}
Then there exist strictly convex functions $\f_j\in C^\infty(\rn)$ and functions $u_j\in C^\infty(\rn)$ satisfying \eqref{normal} and $L_{\f_j}u_j=0$ in $\rn$ for every $j\in\na$. Moreover, there are positive constants $c_n,C_n$ depending only on $n$ such that, throughout $\rn$ and for every $j\in\na$,
\begin{equation}\label{densitybeta}
 \begin{aligned}
 c_n(2\beta-1)^2&\le\det D^2\f_j\le C_n(2\beta-1)^{-2} &&\text{if }n=3,\\
 \text{and}\qquad c_n\beta^4&\le\det D^2\f_j\le C_n\beta^{-4} &&\text{if }n\ge4 .
 \end{aligned}
\end{equation}
With $S_{j,\theta}:=S_{\f_j}(0,\theta)$ for $0<\theta\le1$, we have
\begin{equation}\label{betanorm}
 B_1\subset S_{j,1}\subset B_{\sqrt n}\quad\text{and}\quad
 0<\osc_{S_{j,1}}u_j\qquad\forall\,j\in\na .
\end{equation}
Moreover,
\begin{equation}\label{betafail}
 \lim_{j\to\infty}\frac{[u_j]_{C^{0,\beta}(S_{j,\theta}\cap B_r)}}{\osc_{S_{j,1}}u_j}=\infty
 \qquad\forall\,0<\theta<1\quad\text{and}\quad r>0 .
\end{equation}
\end{thm}

For $0<\lambda\le\Lambda$ let $\alpha^*(n,\lambda,\Lambda)$ denote the supremum of all $\alpha\in(0,1]$ for which there exists $C>0$ such that \eqref{cgholder} holds for every $\f$ satisfying \eqref{hyp} and every $u\in C^2(S_1)\cap L^\infty(S_1)$ satisfying $L_\f u=0$ in $S_1$.

\begin{coro}\label{exponent}
Let $c_n,C_n$ be as in \eqref{densitybeta}, let $0<\lambda\le\Lambda$, and put
\[
 m_3:=\max\{(\lambda/c_3)^{1/2},(C_3/\Lambda)^{1/2}\}\quad\text{and}\quad
 m_n:=\max\{(\lambda/c_n)^{1/4},(C_n/\Lambda)^{1/4}\}\quad\text{if }n\ge4 .
\]
Then
\[
 \alpha^*(n,\lambda,\Lambda)\le
 \begin{cases}
 (1+m_3)/2&\text{if }n=3\text{ and }m_3\le1,\\
 m_n&\text{if }n\ge4\text{ and }m_n\le1 .
 \end{cases}
\]
\end{coro}
\begin{proof}
Put $\beta:=(1+m_3)/2$ if $n=3$ and $\beta:=m_n$ if $n\ge4$. Then $\beta$ satisfies \eqref{betarange}, and the functions $\f_j$ in Theorem~\ref{everybeta} satisfy $\lambda\le\det D^2\f_j\le\Lambda$ by \eqref{densitybeta}. By \eqref{betanorm}, each $\f_j$ satisfies \eqref{hyp}. Suppose \eqref{cgholder} held with some $\alpha\ge\beta$. Since $|X-Y|<1$ for $X,Y\in B_{1/2}$, we would have $[u_j]_{C^{0,\beta}(B_{1/2})}\le C\osc_{S_{j,1}}u_j$ for every $j$. Since $[u_j]_{C^{0,\beta}(S_{j,1/2}\cap B_{1/2})}\le[u_j]_{C^{0,\beta}(B_{1/2})}$, this contradicts \eqref{betafail} with $\theta=r=1/2$.
\end{proof}

\subsection{Organization of the article}
In Section~\ref{sec:motivation}, we motivate the construction in dimension three. In Section~\ref{sec:planar}, we use a partial Legendre transform to construct a family of planar convex functions with prescribed growth and two-sided bounds on their Monge--Amp\`ere densities. In Section~\ref{sec:correction}, we construct a bounded correction to the polynomial $Q(X)=X_1X_3$. Finally, in Section~\ref{sec:proofs}, we rescale the convex functions so that their sublevel sets satisfy the normalization in \eqref{hyp} and prove Theorems~\ref{main} and~\ref{everybeta}.

\section{Motivation for the construction}\label{sec:motivation}

For simplicity, in this section we take $n=3$ and write $X=(x,y,z)\in\re^3$. For $0<a<b<1$ with $a+b=1$ and $T>0$, define the linear map $R_T:\re^3\to\re^3$ by
\begin{equation}\label{motmap}
 R_TX:=(T^ax,T^by,\sqrt T\,z)\qquad\forall\,X\in\re^3 .
\end{equation}
Let $f\in C^\infty(\re^3)$ be strictly convex with $f(0)=0$, $\nabla f(0)=0$, and $0<\lambda\le\det D^2f\le\Lambda<\infty$ in $\re^3$. For $T>0$ put $S_f(0,T):=\{X\in\re^3:f(X)<T\}$ and $\f_T:=T^{-1}f\circ R_T$. Since $\det R_T=T^{3/2}$,
\begin{equation}\label{motsection}
 g_{\f_T}=T^{-3}(\det R_T)^2(g_f\circ R_T)=g_f\circ R_T
 \quad\text{and}\quad S_{\f_T}(0,\theta)=R_T^{-1}S_f(0,\theta T)\qquad\forall\,\theta>0 .
\end{equation}
Moreover, by the chain rule in \eqref{newP},
\begin{equation}\label{motoperator}
 L_{\f_T}(v\circ R_T)=T(L_fv)\circ R_T\qquad\forall\,v\in C^2(\re^3).
\end{equation}
Thus, to disprove \eqref{weak}, it suffices to find $f$ and $v\in C^\infty(\re^3)$ with $L_fv=0$ in $\re^3$ such that, for some $T_0>0$,
\begin{equation}\label{motgeometry}
 B_1\subset R_T^{-1}S_f(0,T)\subset B_{\sqrt3}\qquad\forall\,T\ge T_0
\end{equation}
and
\begin{equation}\label{motgrowth}
 \partial_yv(0)\ne0\quad\text{and}\quad
 \lim_{T\to\infty}T^{-b}\osc_{S_f(0,T)}v=0 .
\end{equation}
Indeed, for $T\ge T_0$, \eqref{motsection} and \eqref{motgeometry} give \eqref{hyp} for $\f_T$, and \eqref{motoperator} gives $L_{\f_T}(v\circ R_T)=0$. Since $\partial_y(v\circ R_T)(0)=T^b\partial_yv(0)$ by \eqref{motmap}, \eqref{motgrowth} yields, for each $0<\theta<1$,
\[
 \frac{\|\nabla(v\circ R_T)\|_{L^\infty(S_{\f_T}(0,\theta))}}{\osc_{S_{\f_T}(0,1)}(v\circ R_T)}
 \ge\frac{T^b|\partial_yv(0)|}{\osc_{S_f(0,T)}v}\longrightarrow\infty\qquad\text{as }T\to\infty .
\]

For $P\in C^\infty(\re^2)$ with $D^2P>0$, put $\Phi(X):=P(x,y)+z^2/2$ and $Q(X):=xz$. Since $D^2\Phi=\operatorname{diag}(D^2P,1)$, \eqref{newP} and \eqref{motmap} give
\begin{equation}\label{motQ}
 L_\Phi Q=0,\quad Q(R_TX)=T^{a+1/2}Q(X),\quad\text{and}\quad\partial_yQ\equiv0 .
\end{equation}
This is where the third coordinate enters. Since $\sup_{B_{\sqrt3}}Q=3/2$ and $\inf_{B_{\sqrt3}}Q=-3/2$, \eqref{motgeometry} and \eqref{motQ} imply, for every bounded $w\in C^\infty(\re^3)$,
\[
 \osc_{S_f(0,T)}(Q+w)\le T^{a+1/2}\osc_{B_{\sqrt3}}Q+2\|w\|_\infty
 =3T^{a+1/2}+2\|w\|_\infty\qquad\forall\,T\ge T_0 .
\]
Consequently, if
\begin{equation}\label{motcondition}
 a+\tfrac12<b ,
\end{equation}
then $v=Q+w$ satisfies \eqref{motgrowth} whenever $\partial_yw(0)\ne0$. We therefore seek $f$ satisfying \eqref{motgeometry} and a bounded smooth $w$ such that
\[
 \|f-\Phi\|_\infty\le1,\quad L_f(Q+w)=0\quad\text{in }\re^3,\quad\text{and}\quad\partial_yw(0)\ne0 .
\]

The planar examples of X.-J. Wang \cite[Example~1]{wang} suggest how to obtain \eqref{motgeometry}. Consider a convex function $\widehat P\in C^1(\re^2)$ satisfying, for some $\sigma>0$,
\begin{equation}\label{planarhom}
 \widehat P(tx,t^{1+\sigma}y)=t^{2+\sigma}\widehat P(x,y)
 \qquad\forall\,t>0\quad\text{and}\quad(x,y)\in\re^2 .
\end{equation}
Put $\widehat\Phi(X):=\widehat P(x,y)+z^2/2$. Taking $T=t^{2+\sigma}$, $a=1/(2+\sigma)$, and $b=(1+\sigma)/(2+\sigma)$ in \eqref{motmap} and using \eqref{planarhom}, we obtain
\[
 \widehat\Phi(R_TX)=T\widehat\Phi(X)\quad\text{and}\quad
 \{X:\widehat\Phi(X)<T\}=R_T\{X:\widehat\Phi(X)<1\}.
\]
Since $b-a-1/2=(\sigma-2)/(2(2+\sigma))$, \eqref{motcondition} holds precisely for $\sigma>2$. For simplicity we choose $b-a-1/2=a$, which gives $\sigma=4$. Then
\begin{equation}\label{motexponents}
 a=\tfrac16,\quad b=\tfrac56,\quad a+\tfrac12=\tfrac23,\quad\text{and}\quad b-a-\tfrac12=\tfrac16 .
\end{equation}

\section{Construction of the planar convex functions}\label{sec:planar}
In \eqref{planarhom} with $\sigma=4$, take $t=T^{1/6}$ and differentiate in $x$. Then
\[
 \widehat P(T^{1/6}x,T^{5/6}y)=T\widehat P(x,y)\quad\text{and}\quad
 \partial_x\widehat P(T^{1/6}x,T^{5/6}y)=T^{5/6}\partial_x\widehat P(x,y).
\]
Thus $\xi:=\partial_x\widehat P(x,y)$ and $y$ both scale by $T^{5/6}$, while $x\xi-\widehat P(x,y)$ scales by $T$. This suggests constructing $P$ by a partial Legendre transform in $\xi$.

For $V\in C^\infty(\re^2)$ with $\partial_\xi^2 V>0$, suppose that the supremum defining the partial Legendre transform $P(x,y):=\sup_{\xi\in\re}(x\xi-V(\xi,y))$ is attained for every $(x,y)\in\re^2$. At $x=\partial_\xi V(\xi,y)$ the identities for this transform yield
\[
 \partial_x^2P(x,y)=\frac1{\partial_\xi^2V(\xi,y)}
 \quad\text{and}\quad
 \det D^2P(x,y)=-\frac{\partial_y^2V(\xi,y)}{\partial_\xi^2V(\xi,y)} .
\]
Thus for $0<\lambda\le\Lambda$ and $x=\partial_\xi V(\xi,y)$,
\[
 \lambda\le\det D^2P(x,y)\le\Lambda
 \quad\Longleftrightarrow\quad
 \lambda\partial_\xi^2V(\xi,y)\le-\partial_y^2V(\xi,y)\le\Lambda\partial_\xi^2V(\xi,y).
\]
Since $\xi$ and $y$ both scale by $T^{5/6}$, the functions $|\xi|^{6/5}$ and $|y|^{6/5}$ scale by $T$. To obtain opposite signs for the second derivatives with respect to $\xi$ and $y$, consider
\[
 \widetilde V(\xi,y):=\tfrac56\big((1+\xi^2)^{3/5}-(1+y^2)^{3/5}\big).
\]
Then
\[
 \partial_\xi^2\widetilde V(\xi,y)=\frac{1+\xi^2/5}{(1+\xi^2)^{7/5}}
 \quad\text{and}\quad
 -\partial_y^2\widetilde V(\xi,y)=\frac{1+y^2/5}{(1+y^2)^{7/5}} .
\]
However,
\[
 -\frac{\partial_y^2\widetilde V(\xi,0)}{\partial_\xi^2\widetilde V(\xi,0)}
 =\frac{(1+\xi^2)^{7/5}}{1+\xi^2/5}
 \longrightarrow\infty\qquad\text{as }|\xi|\to\infty .
\]
To obtain the determinant bounds, we modify $\widetilde V$ and allow the exponent $3/5$ to vary. More precisely, for $\sigma>0$ in \eqref{planarhom} put $\rho:=1/(1+\sigma)$, so that $0<\rho<1$. Define
\begin{equation}\label{pairpowers}
 \gamma:=1+\rho,\quad p:=\frac{\gamma}{\rho},\quad
 a_\rho:=\frac1p=\frac1{2+\sigma},\quad\text{and}\quad
 b_\rho:=\frac1\gamma=\frac{1+\sigma}{2+\sigma}.
\end{equation}
Thus $a_\rho+b_\rho=1$ and $\gamma b_\rho=1$. Hence $((T^{b_\rho}\xi)^2+(T^{b_\rho}y)^2)^{\gamma/2}=T(\xi^2+y^2)^{\gamma/2}$ for every $T>0$. Put $\delta:=(\rho/2)^{2/\gamma}$, so that $\rho-\delta^{\gamma/2}=\rho/2>0$. To make the absolute values of the second derivatives with respect to $\xi$ and $y$ comparable, we replace $\xi^2$ and $y^2$ by $\xi^2+\delta y^2$ and $\delta\xi^2+y^2$, respectively.

\begin{lem}\label{pairlemma}
For every $0<\rho<1$ there exists $P^{(\rho)}\in C^\infty(\re^2)$, even in each variable, such that
\begin{equation}\label{pairhess}
 P^{(\rho)}(0)=0,\quad D^2P^{(\rho)}(0)=I_2,\quad D^2P^{(\rho)}>0,\quad\text{and}\quad
 \delta\le\det D^2P^{(\rho)}\le\delta^{-1}\quad\text{in }\re^2 .
\end{equation}
For $0<\rho\le1/4$ and every $(x,y)\in\re^2$,
\begin{equation}\label{pairgrowth}
 \tfrac\rho4|x|^p+\tfrac12|y|^\gamma-2\le P^{(\rho)}(x,y)
 \le 2\rho|x|^p+2|y|^\gamma+2 .
\end{equation}
\end{lem}
\begin{proof}
Fix $0<\rho<1$. For $(\xi,y)\in\re^2$ define
\begin{equation}\label{radii}
 \mathcal R:=(1+\xi^2+y^2)^{1/2},\quad
 \ell:=(1+\xi^2+\delta y^2)^{1/2},\quad\text{and}\quad
 \tau:=(1+\delta\xi^2+y^2)^{1/2}
\end{equation}
and
\begin{equation}\label{modeldef}
 V(\xi,y):=\frac{\ell^\gamma-\tau^\gamma}{\gamma(1-\delta)} .
\end{equation}
The factor $(1-\delta)^{-1}$ is chosen so that $\partial_\xi^2 V(0,0)=1$. Differentiating \eqref{modeldef} in $\xi$ yields
\begin{equation}\label{pairfirst}
 (1-\delta)\partial_\xi V(\xi,y)=\xi\big(\ell^{\gamma-2}-\delta \tau^{\gamma-2}\big)
\end{equation}
and
\begin{equation}\label{explicitD}
 (1-\delta)\partial_\xi^2 V=
 \ell^{\gamma-2}\left(1-\frac{(2-\gamma)\xi^2}{\ell^2}\right)
 -\delta \tau^{\gamma-2}\left(1-\frac{(2-\gamma)\delta\xi^2}{\tau^2}\right).
\end{equation}
By \eqref{radii}, $\xi^2\le\ell^2$, $\delta\xi^2\le\tau^2$, and $\sqrt\delta\,\mathcal R\le\ell,\tau\le\mathcal R$. Thus both factors in parentheses in \eqref{explicitD} lie in $[\rho,1]$. Since $\gamma-2<0$,
\[
 \mathcal R^{\gamma-2}\le\ell^{\gamma-2}\le\delta^{(\gamma-2)/2}\mathcal R^{\gamma-2}
 \quad\text{and}\quad
 \delta\tau^{\gamma-2}\le\delta^{\gamma/2}\mathcal R^{\gamma-2}=\tfrac\rho2\mathcal R^{\gamma-2}.
\]
Consequently, \eqref{pairfirst} and \eqref{explicitD} imply
\begin{equation}\label{invert}
 (1-\rho/2)|\xi|\mathcal R^{\gamma-2}\le(1-\delta)|\partial_\xi V(\xi,y)|
 \le\delta^{(\gamma-2)/2}|\xi|\mathcal R^{\gamma-2}
\end{equation}
and
\begin{equation}\label{paircurv}
 \tfrac\rho2 \mathcal R^{\gamma-2}\le \rho \ell^{\gamma-2}-\delta \tau^{\gamma-2}
 \le(1-\delta)\partial_\xi^2 V(\xi,y)\le\delta^{(\gamma-2)/2}\mathcal R^{\gamma-2}.
\end{equation}
Interchanging $\xi$ and $y$ in \eqref{radii} interchanges $\ell$ and $\tau$ and preserves $\mathcal R$. Thus $V(\xi,y)=-V(y,\xi)$ by \eqref{modeldef}. Applying \eqref{paircurv} at $(y,\xi)$ gives
\begin{equation}\label{modelbounds}
 \tfrac\rho2 \mathcal R^{\gamma-2}\le -(1-\delta)\partial_y^2 V(\xi,y)
 =(1-\delta)(\partial_\xi^2V)(y,\xi)\le\delta^{(\gamma-2)/2}\mathcal R^{\gamma-2}.
\end{equation}
By \eqref{paircurv}, $\partial_\xi V(\cdot,y)$ is strictly increasing. Since $\partial_\xi V(0,y)=0$ by \eqref{pairfirst} and $\mathcal R\le|\xi|+(1+y^2)^{1/2}$, \eqref{invert} gives
\[
 \operatorname{sgn}(\xi)\,\partial_\xi V(\xi,y)
 \ge \frac{1-\rho/2}{1-\delta}|\xi|\big(|\xi|+(1+y^2)^{1/2}\big)^{\gamma-2}
 \longrightarrow\infty\qquad\text{as }|\xi|\to\infty .
\]
Thus for every $(x,y)\in\re^2$ there exists a unique $\xi_*(x,y)\in\re$ satisfying
\begin{equation}\label{inverse}
 \partial_\xi V(\xi_*(x,y),y)=x .
\end{equation}
Since $\partial_\xi^2V>0$ by \eqref{paircurv}, $\xi_*(x,y)$ uniquely maximizes $x\xi-V(\xi,y)$. Define the partial Legendre transform $P^{(\rho)}:\re^2\to\re$ of $V$ with respect to $\xi$ by
\begin{equation}\label{legendre}
 P^{(\rho)}(x,y):=\max_{\xi\in\re}(x\xi-V(\xi,y))=x\xi_*(x,y)-V(\xi_*(x,y),y)\qquad\forall\,(x,y)\in\re^2 .
\end{equation}
Since $\ell,\tau\ge1$ by \eqref{radii}, $V$ is smooth on $\re^2$. By \eqref{paircurv}, $\partial_\xi^2V(\xi_*(x,y),y)>0$. Thus the implicit function theorem applied to \eqref{inverse} yields $\xi_*\in C^\infty(\re^2)$, and \eqref{legendre} implies $P^{(\rho)}\in C^\infty(\re^2)$. Put
\[
 \kappa_1:=\partial_\xi^2 V(\xi_*(x,y),y),\quad \kappa_2:=\partial_\xi\partial_y V(\xi_*(x,y),y),\quad\text{and}\quad \kappa_3:=-\partial_y^2 V(\xi_*(x,y),y).
\]
Differentiating \eqref{inverse} in $x$ and $y$ gives
\[
 \kappa_1\partial_x\xi_*=1\quad\text{and}\quad \kappa_1\partial_y\xi_*+\kappa_2=0 .
\]
By the chain rule in \eqref{legendre},
\[
 \begin{aligned}
 \partial_x P^{(\rho)}&=\xi_*+\big(x-\partial_\xi V(\xi_*(x,y),y)\big)\partial_x\xi_*\\
 \text{and}\qquad\partial_y P^{(\rho)}&=\big(x-\partial_\xi V(\xi_*(x,y),y)\big)\partial_y\xi_*-\partial_y V(\xi_*(x,y),y).
 \end{aligned}
\]
Hence, by \eqref{inverse},
\begin{equation}\label{first}
 \partial_x\xi_*=1/\kappa_1,\quad \partial_y\xi_*=-\kappa_2/\kappa_1,\quad \partial_x P^{(\rho)}=\xi_*,\quad\text{and}\quad \partial_y P^{(\rho)}=-\partial_y V(\xi_*(x,y),y).
\end{equation}
Differentiating $\partial_xP^{(\rho)}=\xi_*$ and using \eqref{first}, we obtain
\[
 \partial_x^2P^{(\rho)}=\partial_x\xi_*=1/\kappa_1\quad\text{and}\quad
 \partial_y\partial_xP^{(\rho)}=\partial_y\xi_*=-\kappa_2/\kappa_1 .
\]
Differentiating $\partial_yP^{(\rho)}$ in \eqref{first} yields
\[
 \partial_y^2P^{(\rho)}=-\kappa_2\,\partial_y\xi_*-(\partial_y^2V)(\xi_*(x,y),y)=\kappa_3+\kappa_2^2/\kappa_1 .
\]
Combining the three identities and computing the determinant, we obtain
\begin{equation}\label{hessian}
 D^2P^{(\rho)}=\begin{pmatrix}1/\kappa_1&-\kappa_2/\kappa_1\\-\kappa_2/\kappa_1&\kappa_3+\kappa_2^2/\kappa_1\end{pmatrix}
 \quad\text{and}\quad
 \det D^2P^{(\rho)}=\frac{\kappa_3}{\kappa_1} .
\end{equation}
Since $\rho/2=\delta^{\gamma/2}$, \eqref{paircurv}, \eqref{modelbounds}, and \eqref{hessian} yield
\[
 \delta=\frac{\rho/2}{\delta^{(\gamma-2)/2}}\le\det D^2P^{(\rho)}(x,y)
 \le\frac{\delta^{(\gamma-2)/2}}{\rho/2}=\delta^{-1}.
\]
Both leading principal minors $1/\kappa_1$ and $\kappa_3/\kappa_1$ are positive, so $D^2P^{(\rho)}>0$. By \eqref{radii} and \eqref{modeldef}, $V$ is even in each variable. Replacing $\xi$ by $-\xi$ in the maximum in \eqref{legendre} gives $P^{(\rho)}(-x,y)=P^{(\rho)}(x,y)$. Also $P^{(\rho)}(x,-y)=P^{(\rho)}(x,y)$ since $V(\xi,-y)=V(\xi,y)$.

At $(\xi,y)=(0,0)$ we have $\ell=\tau=1$. Hence, by \eqref{pairfirst}, \eqref{explicitD}, and \eqref{modelbounds},
\[
 \partial_\xi V(0,0)=\partial_\xi\partial_y V(0,0)=0
 \quad\text{and}\quad \partial_\xi^2V(0,0)=-\partial_y^2V(0,0)=1 .
\]
By uniqueness in \eqref{inverse}, $\xi_*(0,0)=0$. Hence \eqref{legendre} gives $P^{(\rho)}(0,0)=-V(0,0)=0$. At $(x,y)=(0,0)$ we have $\kappa_1=\kappa_3=1$ and $\kappa_2=0$, so \eqref{hessian} yields $D^2P^{(\rho)}(0)=I_2$. This proves \eqref{pairhess}.

To estimate the partial Legendre transform, use $(u+v)^{\gamma/2}\le u^{\gamma/2}+v^{\gamma/2}$ for $u,v\ge0$. Since $|\xi|^\gamma\le \ell^\gamma\le 1+|\xi|^\gamma+(\rho/2)|y|^\gamma$, interchanging $\xi$ and $y$ yields
\begin{equation}\label{pairV}
 (1-\rho/2)|\xi|^\gamma-|y|^\gamma-1\le\gamma(1-\delta)V(\xi,y)
 \le|\xi|^\gamma-(1-\rho/2)|y|^\gamma+1 .
\end{equation}
To prove \eqref{pairgrowth}, put $\mathfrak{a}_\rho:=1/(\gamma(1-\delta))$ and $\mathfrak{b}_\rho:=(1-\rho/2)\mathfrak{a}_\rho$. For $d>0$, the strictly concave function $\xi\mapsto x\xi-d|\xi|^\gamma$ has derivative $x-d\gamma\operatorname{sgn}(\xi)|\xi|^\rho$. Hence its maximum occurs at $\xi=\operatorname{sgn}(x)(|x|/(d\gamma))^{1/\rho}$, where $x\xi=d\gamma|\xi|^\gamma$. Thus
\[
 \max_{\xi\in\re}(x\xi-d|\xi|^\gamma)=d\rho\left(\frac{|x|}{d\gamma}\right)^{\gamma/\rho}=\frac{\rho}{\gamma}(d\gamma)^{-1/\rho}|x|^p .
\]
By \eqref{legendre} and \eqref{pairV},
\[
 \begin{aligned}
 P^{(\rho)}(x,y)&\ge\max_{\xi\in\re}\big(x\xi-\mathfrak{a}_\rho|\xi|^\gamma\big)
 +\mathfrak{b}_\rho|y|^\gamma-\mathfrak{a}_\rho\\
 \text{and}\qquad P^{(\rho)}(x,y)&\le\max_{\xi\in\re}\big(x\xi-\mathfrak{b}_\rho|\xi|^\gamma\big)
 +\mathfrak{a}_\rho|y|^\gamma+\mathfrak{a}_\rho .
 \end{aligned}
\]
Evaluating the maxima with $d=\mathfrak{a}_\rho$ and $d=\mathfrak{b}_\rho$, respectively, we obtain
\begin{equation}\label{exactgrowth}
 \begin{aligned}
 P^{(\rho)}(x,y)&\ge \frac{\rho}{\gamma}(1-\delta)^{1/\rho}|x|^p+\mathfrak{b}_\rho|y|^\gamma-\mathfrak{a}_\rho\\
 \text{and}\qquad P^{(\rho)}(x,y)&\le\frac{\rho}{\gamma}
 \left(\frac{1-\delta}{1-\rho/2}\right)^{1/\rho}|x|^p+\mathfrak{a}_\rho|y|^\gamma+\mathfrak{a}_\rho .
 \end{aligned}
\end{equation}
If $0<\rho\le1/4$, then $\delta\le\rho/2\le1/8$ and $1<\gamma\le5/4$, so $1/2\le \mathfrak{b}_\rho\le \mathfrak{a}_\rho\le2$. By Bernoulli's inequality,
\[
 (1-\delta)^{1/\rho}\ge(1-\rho/2)^{1/\rho}\ge1-\tfrac1\rho\tfrac\rho2=\tfrac12
 \quad\text{and}\quad
 \left(\frac{1-\delta}{1-\rho/2}\right)^{1/\rho}\le(1-\rho/2)^{-1/\rho}\le2 .
\]
Since $\rho/(2\gamma)\ge\rho/4$, \eqref{exactgrowth} and these bounds imply \eqref{pairgrowth}.
\end{proof}

\section{A bounded correction to the polynomial \texorpdfstring{$Q(X)=X_1X_3$}{Q(X) = X1 X3}}\label{sec:correction}

Fix an integer $n\ge3$. Throughout this section and the next, positive constants may change from one occurrence to the next and depend only on the quantities indicated by their subscripts.

We record an interior estimate for the gradient of weak solutions of uniformly elliptic equations in divergence form (see \cite[Section~6.3.1]{evans}).

\begin{lem}\label{regularity}
Let $r>0$, $0<\mu<1$, $\mathcal B\in C^\infty(\overline B_{2r};\re^{n\times n})$, and $F\in C^\infty(\overline B_{2r};\rn)$. Suppose that
\[
 \mathcal B(X)^{\mathsf T}=\mathcal B(X)\quad\text{and}\quad
 \mu I\le\mathcal B(X)\le\mu^{-1}I\qquad\forall\,X\in\overline B_{2r}.
\]
Assume that $v\in W^{1,2}(B_{2r})$ satisfies $\operatorname{div}(\mathcal B\nabla v)=\operatorname{div}F$ weakly in $B_{2r}$. Then $v$ is smooth in $B_{2r}$ and for each integer $l\ge0$ we have
\begin{equation}\label{localbound}
 \|\nabla v\|_{C^l(\overline B_r)}
 \le C_{\rm loc}\big(\|\nabla v\|_{L^2(B_{2r})}+\|F\|_{W^{l+n,2}(B_{2r})}\big),
\end{equation}
where $C_{\rm loc}$ depends only on $n,r,l,\mu$ and $\|\mathcal B\|_{C^{l+n}(\overline B_{2r})}$.
\end{lem}
\begin{proof}
Put $v_{2r}:=\dashint_{B_{2r}}v$. Then
\begin{equation}\label{meanbound}
 -\operatorname{div}(\mathcal B\nabla(v-v_{2r}))=-\operatorname{div}F\quad\text{and}\quad
 \|v-v_{2r}\|_{L^2(B_{2r})}\le C_n r\|\nabla v\|_{L^2(B_{2r})}.
\end{equation}
Applying the interior estimate in \cite[Section~6.3.1, Theorem~2, (28)]{evans} to $v-v_{2r}$ in \eqref{meanbound} with $m=l+n-1$ and $B_{3r/2}\Subset B_{2r}$, we obtain
\[
 \|v-v_{2r}\|_{W^{l+n+1,2}(B_{3r/2})}\le C_{\rm loc}
 \big(\|\operatorname{div}F\|_{W^{l+n-1,2}(B_{2r})}+\|v-v_{2r}\|_{L^2(B_{2r})}\big).
\]
Here $\|\operatorname{div}F\|_{W^{l+n-1,2}(B_{2r})}\le C_n\|F\|_{W^{l+n,2}(B_{2r})}$. Since $\nabla v\in W^{l+n,2}(B_{3r/2})$ and $l+n-n/2>l$, the embedding $W^{l+n,2}(B_{3r/2})\subset C^l(\overline B_r)$ and \eqref{meanbound} imply \eqref{localbound}. Finally, interior smoothness follows from \cite[Section~6.3.1, Theorem~3]{evans}.
\end{proof}

\subsection{Construction of a bounded correction}
For $X=(X_1,\ldots,X_n)\in\rn$ write $X=(x,y,z)$ with
\begin{equation}\label{coordinates}
 x:=X_1\in\re,\quad y:=X_2\in\re,\quad\text{and}\quad z:=(X_3,\ldots,X_n)\in\re^{n-2}.
\end{equation}
For $1\le k\le n$ let $e_k$ denote the $k$th coordinate vector. With the coordinates in \eqref{coordinates}, put
\begin{equation}\label{proddef}
 Q(X):=X_1X_3=xz_1\qquad\forall\,X\in\rn .
\end{equation}
Then
\begin{equation}\label{blockinv}
 D^2Q=e_1e_3^{\mathsf T}+e_3e_1^{\mathsf T}.
\end{equation}

For Lemmas~\ref{bounded}, \ref{compact}, and \ref{sign} below, let $\Psi\in C^\infty(\rn)$ satisfy
\begin{equation}\label{base}
 D^2\Psi>0,\quad D^2\Psi(0)=I_n,\quad\text{and}\quad
 ((D^2\Psi)^{-1})_{1,3}=0\quad\text{in }\rn .
\end{equation}

For $X\in\rn$ let $\lambda_{\min}(D^2\Psi(X))>0$ denote the smallest eigenvalue of $D^2\Psi(X)$. Fix $\chi\in C_c^\infty(\rn)$ depending only on $n$ such that
\begin{equation}\label{bump}
 \chi\ge0,\quad \chi\not\equiv0,\quad\text{and}\quad \supp{\chi}\subset\{X\in\rn:1/4<|X|<1/2,\ X_1,X_2,X_3>0\}.
\end{equation}
Put $\|D^2\chi\|_\infty:=\sup_{X\in\rn,\,Z\in\rn\ \text{with }|Z|=1}|D^2\chi(X)Z|$ and
\begin{equation}\label{threshold}
 \eta_*:=\min\left\{\frac14,\frac{\displaystyle\min_{Y\in\overline B_1}\lambda_{\min}(D^2\Psi(Y))}{2\|D^2\chi\|_\infty}\right\}.
\end{equation}
For $0<\eta<\eta_*$ and $X\in\rn$ define
\begin{equation}\label{pert}
 f_\eta(X):=\Psi(X)+\eta^3\chi(X/\eta).
\end{equation}

For $M\in\re^{n\times n}$ and $1\le j,k\le n$, let $M^{(k,j)}$ be the matrix obtained by deleting row $k$ and column $j$ of $M$. Define $\mathcal P:\re^{n\times n}\to\re^{n\times n}$ by
\[
 (\mathcal P(M))_{j,k}:=(-1)^{j+k}\det M^{(k,j)}\qquad\forall\,1\le j,k\le n .
\]
Expansion by minors gives $M\mathcal P(M)=(\det M)I_n$, so $\mathcal P(M)=(\det M)M^{-1}$ whenever $\det M\ne0$.

Put
\begin{equation}\label{fields}
 A_\eta:=\mathcal P(D^2f_\eta),\quad \mathcal C:=\mathcal P(D^2\Psi),\quad\text{and}\quad
 F_\eta(X):=-2X_1(A_\eta(X)-\mathcal C(X))e_3 .
\end{equation}

\begin{lem}[A bounded correction to $Q$]\label{bounded}
Assume \eqref{base} and \eqref{bump}. For each $0<\eta<\eta_*$,
\begin{equation}\label{smallpert}
 \tfrac12D^2\Psi\le D^2f_\eta\le\tfrac32D^2\Psi\quad\text{on }\rn\quad\text{and}\quad\|A_\eta-\mathcal C\|_\infty\le C_{n,\Psi} \eta .
\end{equation}
Moreover, there exists $w_\eta\in C^\infty(\rn)\cap L^\infty(\rn)$ with $\int_{B_1}w_\eta=0$ such that
\begin{equation}\label{correcteq}
 L_{f_\eta}(Q+w_\eta)=0\quad\text{and}\quad
 \operatorname{div}(A_\eta\nabla w_\eta)=\operatorname{div}F_\eta\quad\text{in }\rn
\end{equation}
and
\begin{equation}\label{whole}
 \int_{\rn}\langle A_\eta\nabla w_\eta,\nabla w_\eta\rangle
 =\int_{\rn}\langle F_\eta,\nabla w_\eta\rangle\le C_{n,\Psi}\eta^{n+4}.
\end{equation}
Furthermore,
\begin{equation}\label{oscequal}
 \osc_{\rn}w_\eta=\osc_{B_\eta}w_\eta .
\end{equation}
\end{lem}
\begin{proof}
By \eqref{bump} and \eqref{pert}, $\supp{f_\eta-\Psi}\subset \eta\,\supp{\chi}\subset B_{\eta/2}$. Differentiating \eqref{pert} twice and using \eqref{threshold}, we obtain for $X\in B_{\eta/2}$
\[
 \|D^2(f_\eta-\Psi)(X)\|=\eta\|D^2\chi(X/\eta)\|\le \eta\|D^2\chi\|_\infty
 <\tfrac12\min_{Y\in\overline B_1}\lambda_{\min}(D^2\Psi(Y))\le\tfrac12\lambda_{\min}(D^2\Psi(X)).
\]
Since $D^2(f_\eta-\Psi)=0$ outside $B_{\eta/2}$, for every $X,Z\in\rn$ we have
\[
 |\langle D^2(f_\eta-\Psi)(X)Z,Z\rangle|\le\tfrac12\lambda_{\min}(D^2\Psi(X))|Z|^2
 \le\tfrac12\langle D^2\Psi(X)Z,Z\rangle .
\]
Thus $\tfrac12D^2\Psi\le D^2f_\eta\le\tfrac32D^2\Psi$ on $\rn$.
Consequently, with $\nu_R:=\min_{\overline B_R}\lambda_{\min}(D^2\Psi)$ and $M_R:=\max_{\overline B_R}\|D^2\Psi\|$ for $R\ge1$,
\[
 \nu_R/2\le\lambda_{\min}(D^2f_\eta(X))\le\|D^2f_\eta(X)\|\le3M_R/2
 \qquad\forall\,X\in\overline B_R .
\]
By \eqref{fields}, $A_\eta=g_{f_\eta}(D^2f_\eta)^{-1}$ and $\mathcal C=g_\Psi(D^2\Psi)^{-1}$. Thus each eigenvalue of $A_\eta$ is a product of $n-1$ eigenvalues of $D^2f_\eta$. Hence
\begin{equation}\label{localell}
 (\nu_R/2)^{n-1}I\le A_\eta\le(3M_R/2)^{n-1}I\qquad\text{on }\overline B_R .
\end{equation}
Since each entry of $\mathcal P(M)$ is a homogeneous polynomial of degree $n-1$ in the entries of $M$, we obtain
\begin{equation}\label{minorbound}
 \|D\mathcal P(M)[N]\|\le C_n\|M\|^{n-2}\|N\|\qquad\forall\,M\in\re^{n\times n}\quad\text{and}\quad N=N^{\mathsf T}\in\re^{n\times n}.
\end{equation}
For $X\in\rn$ and $0\le t\le1$ put
\begin{equation}\label{matrixpath}
 \mathcal J_t(X):=(1-t)D^2\Psi(X)+tD^2f_\eta(X)=D^2\Psi(X)+t\eta D^2\chi(X/\eta).
\end{equation}
By \eqref{fields} and the fundamental theorem of calculus,
\begin{equation}\label{minorpath}
 (A_\eta-\mathcal C)(X)=\mathcal P(\mathcal J_1(X))-\mathcal P(\mathcal J_0(X))
 =\int_0^1 D\mathcal P(\mathcal J_t(X))[D^2(f_\eta-\Psi)(X)]\,dt .
\end{equation}
Since $0<\mathcal J_t(X)\le\tfrac32D^2\Psi(X)\le\tfrac32 M_1 I$ on $B_1$ and $f_\eta=\Psi$ outside $B_1$ by \eqref{bump}--\eqref{pert}, \eqref{minorbound} and \eqref{minorpath} imply
\[
 \begin{aligned}
 \|A_\eta-\mathcal C\|_\infty
 &\le C_n\sup_{X\in B_1}\int_0^1\|\mathcal J_t(X)\|^{n-2}\|D^2(f_\eta-\Psi)(X)\|\,dt\\
 &\le C_n(3M_1/2)^{n-2}\|D^2(f_\eta-\Psi)\|_\infty
 = C_n(3M_1/2)^{n-2}\eta\|D^2\chi\|_\infty .
 \end{aligned}
\]
This proves the second bound in \eqref{smallpert}.

By \cite[p.~462, Lemma (Divergence-free rows)]{evans}, the rows of $(\det Du)(Du)^{-\mathsf T}$ are divergence free for $u\in C^2(\rn;\rn)$ with $\det Du\ne0$. Taking $u=\nabla f_\eta$ and $u=\nabla\Psi$ and using the symmetry of $D^2f_\eta$ and $D^2\Psi$, we obtain
\begin{equation}\label{divfree}
 \sum_{j=1}^n\partial_j(A_\eta)_{j,k}=\sum_{j=1}^n\partial_j(\mathcal C)_{j,k}=0\qquad\forall\,k=1,\ldots,n .
\end{equation}
By \eqref{newP}, \eqref{blockinv}, \eqref{base}, and \eqref{fields}, $L_{f_\eta}Q=\tr(A_\eta D^2Q)=2(A_\eta)_{1,3}$ and $\mathcal C_{1,3}=0$. Applying \eqref{divfree} with $k=3$, we obtain
\begin{equation}\label{source}
 \begin{aligned}
 \operatorname{div}F_\eta
 &=-2\sum_{j=1}^n\partial_j\big(X_1(A_\eta-\mathcal C)_{j,3}\big)\\
 &=-2(A_\eta-\mathcal C)_{1,3}-2X_1\sum_{j=1}^n\partial_j(A_\eta-\mathcal C)_{j,3}
 =-2(A_\eta)_{1,3}=-L_{f_\eta}Q .
 \end{aligned}
\end{equation}
By \eqref{pert} and \eqref{fields}, $A_\eta=\mathcal C$ outside $\eta\,\supp{\chi}$. Thus $|X_1|<\eta/2$ on $\supp{F_\eta}$ by \eqref{bump}. Using \eqref{smallpert}, we obtain
\begin{equation}\label{supportF}
 \supp{F_\eta}\subset \eta\,\supp{\chi}\subset B_{\eta/2}\setminus\overline B_{\eta/4}\quad\text{and}\quad
 \|F_\eta\|_\infty\le \eta\|A_\eta-\mathcal C\|_\infty\le C_{n,\Psi} \eta^2 .
\end{equation}

Let $\mathcal H_\eta$ consist of $v\in W^{1,2}_{\rm loc}(\rn)$ with $\int_{B_1}v=0$ and
\[
 \|v\|_\eta^2:=\int_{\rn}\langle A_\eta\nabla v,\nabla v\rangle<\infty .
\]
For $R>1$ and $v\in\mathcal H_\eta$ put $v_R:=\dashint_{B_R}v$. Since $\int_{B_1}v=0$, Cauchy--Schwarz yields
\[
 |v_R|=\left|\dashint_{B_1}(v_R-v)\right|\le |B_1|^{-1/2}\|v-v_R\|_{L^2(B_1)} .
\]
Hence, by Poincar\'e's inequality,
\[
 \|v\|_{L^2(B_R)}\le\|v-v_R\|_{L^2(B_R)}+|B_R|^{1/2}|v_R|
 \le(1+R^{n/2})\|v-v_R\|_{L^2(B_R)}
 \le C_n R(1+R^{n/2})\|\nabla v\|_{L^2(B_R)} .
\]
Moreover, by \eqref{localell},
\[
 (\nu_R/2)^{n-1}\|\nabla v\|_{L^2(B_R)}^2
 \le\int_{B_R}\langle A_\eta\nabla v,\nabla v\rangle\le\|v\|_\eta^2 .
\]
Consequently, since $R>1$,
\begin{equation}\label{boxbound}
 \|v\|_{W^{1,2}(B_R)}\le C_n R(1+R^{n/2})\|\nabla v\|_{L^2(B_R)}
 \le C_n R(1+R^{n/2})(2/\nu_R)^{(n-1)/2}\|v\|_\eta .
\end{equation}
By \eqref{boxbound}, $\|v\|_\eta=0$ implies $v=0$ a.e. on $B_R$ for every $R>1$. Thus $\|\cdot\|_\eta$ is the norm induced by the inner product
\[
 \langle v,\widetilde v\rangle_\eta:=\int_{\rn}\langle A_\eta\nabla v,\nabla\widetilde v\rangle
 \qquad\forall\,v,\widetilde v\in\mathcal H_\eta .
\]
To prove that $(\mathcal H_\eta,\|\cdot\|_\eta)$ is complete, let $(v_j)$ be a Cauchy sequence in $\mathcal H_\eta$. By \eqref{boxbound} and the definition of $\|\cdot\|_\eta$, there exist $v\in W^{1,2}_{\rm loc}(\rn)$ and $G\in L^2(\rn;\rn)$ such that
\[
 v_j\to v\quad\text{in }W^{1,2}(B_R)\quad\forall\,R>1
 \quad\text{and}\quad A_\eta^{1/2}\nabla v_j\to G\quad\text{in }L^2(\rn;\rn).
\]
Since $A_\eta^{1/2}$ is bounded on each $B_R$, $G=A_\eta^{1/2}\nabla v$ a.e. on $\rn$. Thus $\int_{B_1}v=0$, $v\in\mathcal H_\eta$, and $\|v_j-v\|_\eta\to0$.

By \eqref{localell} with $R=1$ and \eqref{supportF},
\begin{equation}\label{dualbound}
 \|A_\eta^{-1/2}F_\eta\|_{L^2(B_{\eta/2})}
 \le(2/\nu_1)^{(n-1)/2}|B_{\eta/2}|^{1/2}\|F_\eta\|_\infty
 \le C_{n,\Psi}\eta^{2+n/2}.
\end{equation}
Hence Cauchy--Schwarz and \eqref{dualbound} yield
\[
 \Big|\int_{\rn}\langle F_\eta,\nabla v\rangle\Big|
 \le\|A_\eta^{-1/2}F_\eta\|_{L^2(B_{\eta/2})}\|v\|_\eta
 \le C_{n,\Psi} \eta^{2+n/2}\|v\|_\eta\qquad\forall\,v\in\mathcal H_\eta .
\]
By the Riesz representation theorem for Hilbert spaces, a unique $w_\eta\in\mathcal H_\eta$ satisfies
\begin{equation}\label{variation}
 \int_{\rn}\langle A_\eta\nabla w_\eta,\nabla v\rangle
 =\int_{\rn}\langle F_\eta,\nabla v\rangle\qquad\forall\,v\in\mathcal H_\eta .
\end{equation}
For $\psi\in C_c^\infty(\rn)$ put $v:=\psi-\dashint_{B_1}\psi$. Since $\int_{B_1}v=0$ and $\nabla v=\nabla\psi$ has compact support, $v\in\mathcal H_\eta$. Testing \eqref{variation} with $v$ yields $\operatorname{div}(A_\eta\nabla w_\eta)=\operatorname{div}F_\eta$ on $\rn$. For each $R>1$ take
\[
 2r=R\quad\text{and}\quad \mu:=\min\big\{1/2,(\nu_R/2)^{n-1},(2/(3M_R))^{n-1}\big\}.
\]
Then $\mu I\le A_\eta\le\mu^{-1}I$ on $\overline B_R$ by \eqref{localell}. Since $A_\eta$ and $F_\eta$ are smooth and $w_\eta\in W^{1,2}(B_R)$ by \eqref{boxbound}, Lemma~\ref{regularity} yields $w_\eta\in C^\infty(B_R)$ for every $R>1$. Hence $w_\eta\in C^\infty(\rn)$. By \eqref{divfree},
\[
 \operatorname{div}(A_\eta\nabla w_\eta)=
 \sum_{k=1}^n\Big(\sum_{j=1}^n\partial_j(A_\eta)_{j,k}\Big)\partial_kw_\eta+\tr(A_\eta D^2w_\eta)
 =\tr(A_\eta D^2w_\eta).
\]
Hence \eqref{newP} and \eqref{source} yield $L_{f_\eta}w_\eta=\operatorname{div}F_\eta=-L_{f_\eta}Q$.

Taking $v=w_\eta$ in \eqref{variation} and using \eqref{supportF}, we obtain
\[
 \|w_\eta\|_\eta^2=\int_{\rn}\langle F_\eta,\nabla w_\eta\rangle
 \le\|A_\eta^{-1/2}F_\eta\|_{L^2(B_{\eta/2})}\|w_\eta\|_\eta .
\]
Hence, by \eqref{dualbound},
\[
 \|w_\eta\|_\eta^2\le\int_{B_{\eta/2}}\langle A_\eta^{-1}F_\eta,F_\eta\rangle\le C_{n,\Psi}\eta^{n+4}.
\]
This proves \eqref{whole}.

For \eqref{oscequal}, fix $\epss\in\{-1,1\}$ and put
\[
 b_\eta:=\max_{\overline B_\eta}(\epss w_\eta),\quad
 v:=(\epss w_\eta-b_\eta)_+,\quad\text{and}\quad v_0:=v-\dashint_{B_1}v .
\]
The chain rule for Sobolev functions applied to $t\mapsto t_+$ gives $\nabla v_0=\epss\mathbf1_{\{v>0\}}\nabla w_\eta$ a.e. Hence
\[
 \langle A_\eta\nabla v_0,\nabla v_0\rangle
 =\mathbf1_{\{v>0\}}\langle A_\eta\nabla w_\eta,\nabla w_\eta\rangle
 =\epss\langle A_\eta\nabla w_\eta,\nabla v_0\rangle\quad\text{a.e.}
\]
Thus $\|v_0\|_\eta\le\|w_\eta\|_\eta$ and $\int_{B_1}v_0=0$, so $v_0\in\mathcal H_\eta$. By the definition of $b_\eta$, $v=0$ on $\overline B_\eta$. Hence $\nabla v_0=0$ a.e. on $B_\eta$, which contains $\supp{F_\eta}$ by \eqref{supportF}. Testing \eqref{variation} with $v_0$, we obtain
\[
 \|v_0\|_\eta^2=\epss\int_{\rn}\langle A_\eta\nabla w_\eta,\nabla v_0\rangle
 =\epss\int_{B_\eta}\langle F_\eta,\nabla v_0\rangle=0 .
\]
By \eqref{boxbound}, $v_0=0$. Thus $v$ is constant and vanishes on $B_\eta$, so $\epss w_\eta\le b_\eta$ on $\rn$. Taking both signs gives $w_\eta\in L^\infty(\rn)$ and $\osc_{\rn}w_\eta=\osc_{\overline B_\eta}w_\eta=\osc_{B_\eta}w_\eta$ by continuity, proving \eqref{oscequal}.
\end{proof}

\subsection{The rescaled corrections}
With $\omega_{n-1}:=|\partial B_1|$, define
\begin{equation}\label{kernel}
 \Gamma(W):=-\frac{|W|^{2-n}}{(n-2)\omega_{n-1}}\quad\forall\,W\ne0
 \qquad\text{and}\qquad \mathcal U:=2\Gamma*\partial_{13}\chi .
\end{equation}
Since $\Gamma=-\Phi$ for the fundamental solution $\Phi$ of Laplace's equation in \cite[Section~2.2.1]{evans}, Theorem~1 there yields
\begin{equation}\label{fundamental}
 \Delta\mathcal U=2\partial_{13}\chi\quad\text{in }\rn .
\end{equation}

\begin{remark}[Motivation for the bounded correction]
To motivate Lemma~\ref{compact}, consider $\Psi_2(X):=|X|^2/2$. With $\chi$ as in \eqref{bump} and $\eta>0$ put $\widetilde f_\eta(X):=\Psi_2(X)+\eta^3\chi(X/\eta)$ for $X\in\rn$. The factor $\eta^3$ makes the Hessian perturbation of order $\eta$. Indeed,
\[
 D^2\widetilde f_\eta(\eta W)=I_n+\eta D^2\chi(W)\quad\text{and}\quad
 (D^2\widetilde f_\eta(\eta W))^{-1}=I_n-\eta D^2\chi(W)+O(\eta^2)
\]
uniformly in $W\in\rn$ as $\eta\downarrow0$ since $D^2\chi$ is bounded. To cancel the term of order $\eta$, take $\widetilde w_\eta(X):=\eta^3\mathcal U(X/\eta)$ for $X\in\rn$, with $\mathcal U$ as in \eqref{kernel}. Since $D^2\widetilde w_\eta(\eta W)=\eta D^2\mathcal U(W)$ and $\Delta Q=0$, by \eqref{newP}, \eqref{blockinv}, and \eqref{fundamental} we obtain, locally uniformly in $W\in\rn$ as $\eta\downarrow0$,
\[
\begin{aligned}
 \frac{L_{\widetilde f_\eta}(Q+\widetilde w_\eta)(\eta W)}{g_{\widetilde f_\eta}(\eta W)}
 &=\tr\big((I_n-\eta D^2\chi(W)+O(\eta^2))(D^2Q+\eta D^2\mathcal U(W))\big)\\
 &=\eta\big(\Delta\mathcal U(W)-\tr(D^2\chi(W)D^2Q)\big)+O(\eta^2)\\
 &=\eta\big(\Delta\mathcal U(W)-2\partial_{13}\chi(W)\big)+O(\eta^2)=O(\eta^2).
\end{aligned}
\]
\end{remark}

Let $w_\eta$ be as in Lemma~\ref{bounded}. For $0<\eta<\eta_*$ and $W\in\rn$ define
\begin{equation}\label{scaledw}
 E_\eta(W):=\eta^{-3}(w_\eta(\eta W)-w_\eta(0)).
\end{equation}

We write $v_j\to v$ in $C^\infty_{\rm loc}(\rn)$ if $D^\alpha v_j\to D^\alpha v$ uniformly on compact subsets of $\rn$ for every multi-index $\alpha$.

\begin{lem}[Limit of the rescaled corrections]\label{compact}
Assume \eqref{base} and \eqref{bump}. Then the functions in \eqref{scaledw} satisfy
\begin{equation}\label{fullconv}
 E_\eta\longrightarrow\mathcal U-\mathcal U(0)\quad\text{in }C^\infty_{\rm loc}(\rn)\qquad\text{as }\eta\downarrow0 .
\end{equation}
\end{lem}
\begin{proof}
Fix $R>1$ and $0<\eta<\min\{\eta_*,1/(2R)\}$. By \eqref{scaledw}, $\nabla E_\eta(W)=\eta^{-2}\nabla w_\eta(\eta W)$. By the chain rule and \eqref{correcteq},
\[
 \operatorname{div}_W(A_\eta(\eta W)\nabla E_\eta)
 =\eta^{-1}\big(\operatorname{div}(A_\eta\nabla w_\eta)\big)(\eta W)
 =\eta^{-1}(\operatorname{div}F_\eta)(\eta W).
\]
Since $2\eta R<1$, \eqref{localell} with $R=1$ applies on $B_{2\eta R}$. By \eqref{scaledw} and \eqref{whole},
\[
 \begin{aligned}
 \|\nabla E_\eta\|_{L^2(B_{2R})}^2
 &=\eta^{-4}\int_{B_{2R}}|\nabla w_\eta(\eta W)|^2\,dW
 =\eta^{-n-4}\int_{B_{2\eta R}}|\nabla w_\eta(X)|^2\,dX\\
 &\le (2/\nu_1)^{n-1}\eta^{-n-4}\int_{\rn}\langle A_\eta\nabla w_\eta,\nabla w_\eta\rangle
 \le (2/\nu_1)^{n-1}\eta^{-n-4}C_{n,\Psi}\eta^{n+4}\le C_{n,\Psi}.
 \end{aligned}
\]
Since $\eta^{-1}(\operatorname{div}F_\eta)(\eta W)=\operatorname{div}_W(\eta^{-2}F_\eta(\eta W))$, we conclude that
\begin{equation}\label{blow}
 \operatorname{div}_W(A_\eta(\eta W)\nabla E_\eta)=\operatorname{div}_W(\eta^{-2}F_\eta(\eta W))
 \quad\text{and}\quad \int_{B_{2R}}|\nabla E_\eta|^2\le C_{n,\Psi} .
\end{equation}
By \eqref{pert}, $D^2(f_\eta-\Psi)(\eta W)=\eta D^2\chi(W)$. Hence, by \eqref{fields} and the fundamental theorem of calculus,
\begin{equation}\label{quotient}
 \begin{aligned}
 \frac{(A_\eta-\mathcal C)(\eta W)}{\eta}
 &=\frac{\mathcal P(D^2\Psi(\eta W)+\eta D^2\chi(W))-\mathcal P(D^2\Psi(\eta W))}{\eta}\\
 &=\frac1\eta\int_0^1\frac{d}{dt}\mathcal P\big(D^2\Psi(\eta W)+t\eta D^2\chi(W)\big)\,dt\\
 &=\int_0^1 D\mathcal P\big(D^2\Psi(\eta W)+t\eta D^2\chi(W)\big)[D^2\chi(W)]\,dt .
 \end{aligned}
\end{equation}
For symmetric $N$, differentiation at $t=0$ yields
\begin{equation}\label{linearpart}
 D\mathcal P(I)[N]=\left.\frac{d}{dt}\big(\det(I+tN)(I+tN)^{-1}\big)\right|_{t=0}=(\tr N)I-N .
\end{equation}

For each integer $k\ge0$ write $\|\cdot\|_{k,R}:=\|\cdot\|_{C^k(\overline B_{2R})}$. Since $\eta B_{2R}\subset B_1$ and $D^2\Psi(0)=I$ by \eqref{base},
\[
 \|D^2\Psi(\eta\,\cdot)-I\|_{0,R}\le 2R\eta\|D^3\Psi\|_{L^\infty(B_1)}
 \quad\text{and}\quad
 D_W^j[D^2\Psi(\eta W)]=\eta^jD^{j+2}\Psi(\eta W)\quad\forall\,1\le j\le k .
\]
Since $\eta^j\le\eta$ for $j\ge1$ and $0<\eta<1$, \eqref{matrixpath} yields
\begin{equation}\label{pathcontrol}
 \sup_{0\le t\le1}\|\mathcal J_t(\eta\,\cdot)-I\|_{k,R}
 \le\|D^2\Psi(\eta\,\cdot)-I\|_{k,R}+\eta\|D^2\chi\|_{k,R}\le C_{n,\Psi,R,k}\eta .
\end{equation}

For $N\in C^\infty(\overline B_{2R};\re^{n\times n})$ and $\mathcal T\in\{\mathcal P,D\mathcal P\}$, the fundamental theorem of calculus yields
\[
 \mathcal T(I+N)-\mathcal T(I)=\int_0^1D\mathcal T(I+tN)[N]\,dt .
\]
The entries of $D\mathcal P$ and $D^2\mathcal P$ are homogeneous polynomials of degrees $n-2$ and $n-3$, respectively. Leibniz's rule implies $\|gh\|_{k,R}\le C_{n,k}\|g\|_{k,R}\|h\|_{k,R}$. Applying this inequality to each monomial, we obtain
\begin{equation}\label{polycontrol}
 \|\mathcal T(I+N)-\mathcal T(I)\|_{k,R}
 \le C_{n,k}(1+\|N\|_{k,R})^{n-2}\|N\|_{k,R}.
\end{equation}
Apply \eqref{polycontrol} with $N=\mathcal J_t(\eta\,\cdot)-I$ for $0\le t\le1$. Then \eqref{pathcontrol} gives
\begin{equation}\label{polyclose}
 \sup_{0\le t\le1}\|\mathcal T(\mathcal J_t(\eta\,\cdot))-\mathcal T(I)\|_{k,R}
 \le C_{n,\Psi,R,k}\eta\qquad\forall\,\mathcal T\in\{\mathcal P,D\mathcal P\}.
\end{equation}
Put $\mathcal D_\eta(W):=\eta^{-1}(A_\eta-\mathcal C)(\eta W)$ for $W\in\rn$. Since $\mathcal P(I)=I$, \eqref{fields} and \eqref{matrixpath} give
\[
 A_\eta(\eta W)-I=\mathcal P(D^2f_\eta(\eta W))-\mathcal P(I)
 =\mathcal P(\mathcal J_1(\eta W))-\mathcal P(I).
\]
Moreover, by \eqref{quotient}, \eqref{matrixpath}, and \eqref{linearpart} with $N=D^2\chi(W)$,
\[
 \mathcal D_\eta(W)-(\Delta\chi(W))I+D^2\chi(W)
 =\int_0^1\big(D\mathcal P(\mathcal J_t(\eta W))-D\mathcal P(I)\big)[D^2\chi(W)]\,dt .
\]
Hence, by \eqref{polyclose} and the product rule,
\begin{equation}\label{coflimit}
 \|A_\eta(\eta\,\cdot)-I\|_{k,R}
 +\|\mathcal D_\eta-(\Delta\chi)I+D^2\chi\|_{k,R}
 \le C_{n,\Psi,R,k}\eta(1+\|D^2\chi\|_{k,R})\le C_{n,\Psi,R,k}\eta .
\end{equation}

By \eqref{base} and \eqref{fields}, $\mathcal C_{1,3}=g_\Psi((D^2\Psi)^{-1})_{1,3}=0$. Thus the chain rule and \eqref{source} yield
\[
 \operatorname{div}_W(\eta^{-2}F_\eta(\eta W))
 =\eta^{-1}(\operatorname{div}F_\eta)(\eta W)
 =-2\eta^{-1}(A_\eta)_{1,3}(\eta W)=-2(\mathcal D_\eta)_{1,3}(W).
\]
Since $((\Delta\chi)I)_{1,3}=0$, taking the $(1,3)$ entry in \eqref{coflimit} gives
\begin{equation}\label{divlimit}
 \|\operatorname{div}_W(\eta^{-2}F_\eta(\eta\,\cdot))-2\partial_{13}\chi\|_{k,R}
 =2\|(\mathcal D_\eta)_{1,3}+\partial_{13}\chi\|_{k,R}\le C_{n,\Psi,R,k}\eta .
\end{equation}

With $C_{n,\Psi,R,0}>0$ from \eqref{coflimit}, put
$\eta_{\rm loc}:=\min\{\eta_*,1/(2R),1/(2C_{n,\Psi,R,0})\}$.
For $0<\eta<\eta_{\rm loc}$, \eqref{coflimit} with $k=0$ gives
\[
 \|A_\eta(\eta\,\cdot)-I\|_{0,R}\le C_{n,\Psi,R,0}\eta\le\tfrac12 .
\]
Moreover, by \eqref{coflimit},
\[
 \|A_\eta(\eta\,\cdot)\|_{k,R}+\|\mathcal D_\eta\|_{k,R}
 \le\|I\|_{k,R}+\|(\Delta\chi)I-D^2\chi\|_{k,R}+C_{n,\Psi,R,k}\eta\le C_{n,\Psi,R,k}.
\]
By \eqref{fields}, $\eta^{-2}F_\eta(\eta W)=-2W_1\mathcal D_\eta(W)e_3$. Thus the product rule yields
\[
 \|\eta^{-2}F_\eta(\eta\,\cdot)\|_{k,R}
 =2\|W_1\mathcal D_\eta e_3\|_{k,R}\le C_{n,k}(2R+1)\|\mathcal D_\eta\|_{k,R}\le C_{n,\Psi,R,k}.
\]
Consequently, for every integer $k\ge0$ and $0<\eta<\eta_{\rm loc}$,
\begin{equation}\label{scaledcoeff}
 \tfrac12 I\le A_\eta(\eta W)\le\tfrac32 I\quad\text{on }\overline B_{2R}\quad\text{and}\quad
 \|A_\eta(\eta\,\cdot)\|_{k,R}+\|\eta^{-2}F_\eta(\eta\,\cdot)\|_{k,R}\le C_{n,\Psi,R,k}.
\end{equation}

Fix an integer $l\ge0$. By \eqref{scaledcoeff} with $k=l+n$,
\[
 \|\eta^{-2}F_\eta(\eta\,\cdot)\|_{W^{l+n,2}(B_{2R})}
 \le C_{n,l}|B_{2R}|^{1/2}\|\eta^{-2}F_\eta(\eta\,\cdot)\|_{l+n,R}\le C_{n,\Psi,R,l}.
\]
In Lemma~\ref{regularity} take $r=R$, $\mu=1/2$, $\mathcal B(W)=A_\eta(\eta W)$, $F(W)=\eta^{-2}F_\eta(\eta W)$, and $v=E_\eta$. By \eqref{blow}, $\operatorname{div}(\mathcal B\nabla v)=\operatorname{div}F$ in $B_{2R}$. By \eqref{fields}, \eqref{scaledw}, and Lemma~\ref{bounded}, $\mathcal B$, $F$, and $v$ are smooth and $\mathcal B$ is symmetric. Since $3/2\le\mu^{-1}$, \eqref{scaledcoeff} gives $\mu I\le\mathcal B\le\mu^{-1}I$ and, with $k=l+n$, $C_{\rm loc}\le C_{n,\Psi,R,l}$. Thus \eqref{localbound} and \eqref{blow} yield
\begin{equation}\label{resgrad}
 \|\nabla E_\eta\|_{C^l(\overline B_R)}
 \le C_{\rm loc}\big(\|\nabla E_\eta\|_{L^2(B_{2R})}
 +\|\eta^{-2}F_\eta(\eta\,\cdot)\|_{W^{l+n,2}(B_{2R})}\big)\le C_{n,\Psi,R,l}.
\end{equation}
Since $E_\eta(0)=0$ by \eqref{scaledw},
\[
 |E_\eta(W)|=\left|\int_0^1\langle\nabla E_\eta(tW),W\rangle\,dt\right|
 \le R\|\nabla E_\eta\|_{L^\infty(B_R)}\qquad\forall\,W\in\overline B_R .
\]
Hence, by \eqref{resgrad},
\begin{equation}\label{rescompact}
 \|E_\eta\|_{C^{l+1}(\overline B_R)}
 \le\|E_\eta\|_{L^\infty(B_R)}+C_{n,l}\|\nabla E_\eta\|_{C^l(\overline B_R)}
 \le C_{n,l}(1+R)\|\nabla E_\eta\|_{C^l(\overline B_R)}\le C_{n,\Psi,R,l}.
\end{equation}
Let $\eta_j\downarrow0$. For each integer $R\ge2$ there exists $j_R$ such that $\eta_j<\eta_{\rm loc}(n,\Psi,R)$ for $j\ge j_R$. Thus \eqref{rescompact} bounds $(E_{\eta_j})_{j\ge j_R}$ in $C^{l+1}(\overline B_R)$ for every integer $l\ge0$. By Arzel\`a--Ascoli and a diagonal subsequence argument over $R$ and $l$, a subsequence, still denoted by $(E_{\eta_j})$, converges to some $E$ in $C^\infty_{\rm loc}(\rn)$.

By \eqref{divfree}, for $0<\eta<\eta_*$,
\[
 \sum_{i=1}^n\partial_{W_i}[(A_\eta)_{i,k}(\eta W)]
 =\eta\sum_{i=1}^n(\partial_i(A_\eta)_{i,k})(\eta W)=0\qquad\forall\,W\in\rn\quad\text{and}\quad k=1,\ldots,n .
\]
Thus the product rule in \eqref{blow} and the convergence in \eqref{coflimit} yield
\[
 \operatorname{div}_W(\eta_j^{-2}F_{\eta_j}(\eta_j W))
 =\tr\big(A_{\eta_j}(\eta_j W)D^2E_{\eta_j}(W)\big)
 \longrightarrow\tr(I D^2E(W))=\Delta E(W)
\]
locally uniformly as $j\to\infty$. By \eqref{divlimit}, the limit is $2\partial_{13}\chi(W)$. Since $E_{\eta_j}(0)=0$ by \eqref{scaledw} and the bound in \eqref{blow} is independent of $R$,
\begin{equation}\label{limitE}
 E(0)=0,\quad \Delta E=2\partial_{13}\chi\quad\text{in }\rn,\quad\text{and}\quad
 \int_{\rn}|\nabla E|^2=\lim_{R\to\infty}\lim_{j\to\infty}\int_{B_{2R}}|\nabla E_{\eta_j}|^2\le C_{n,\Psi}.
\end{equation}

Since $\Gamma\in L^1_{\rm loc}(\rn)$ and $\partial_{13}\chi\in C_c^\infty(\rn)$, \eqref{kernel} implies $\mathcal U\in C^\infty(\rn)$.
For $|W|\ge1$ and $Z\in\supp{\chi}$, \eqref{bump} implies $|W-Z|\ge |W|/2$. Differentiating under the integral in \eqref{kernel} and integrating by parts twice, we obtain
\[
 \nabla\mathcal U(W)=2\int_{\rn}(\nabla\partial_{13}\Gamma)(W-Z)\chi(Z)\,dZ\qquad\forall\,|W|\ge1 .
\]
Since $|D^3\Gamma(V)|\le C_n|V|^{-n-1}$ for $V\ne0$ by \eqref{kernel} and $\chi$ depends only on $n$,
\begin{equation}\label{farfield}
 |\nabla\mathcal U(W)|\le C_n\int_{\supp{\chi}}|W-Z|^{-n-1}\chi(Z)\,dZ
 \le C_n|W|^{-n-1}\qquad\forall\,|W|\ge1 .
\end{equation}
By \eqref{farfield},
\[
 \int_{\rn\setminus B_1}|\nabla\mathcal U|^2\le C_n\int_1^\infty r^{-2n-2}r^{n-1}\,dr<\infty .
\]
Thus $\nabla\mathcal U\in L^2(\rn)$. By \eqref{fundamental} and \eqref{limitE}, each component $H$ of $\nabla(E-\mathcal U)$ is harmonic and belongs to $L^2(\rn)$. By the mean value property for harmonic functions,
\[
 |H(W)|\le |B_R|^{-1/2}\|H\|_{L^2(\rn)}\longrightarrow0
 \qquad\text{as }R\to\infty\quad\forall\,W\in\rn .
\]
Hence $\nabla E=\nabla\mathcal U$. Since $E(0)=0$ by \eqref{limitE}, every subsequential limit $E$ satisfies
\begin{equation}\label{identified}
 E(W)=\mathcal U(W)-\mathcal U(0)\qquad\forall\,W\in\rn .
\end{equation}
If \eqref{fullconv} were false, there would exist $R>1$, an integer $l\ge0$, $\eps>0$, and a sequence $\eta_j\downarrow0$ such that
\[
 \|E_{\eta_j}-\mathcal U+\mathcal U(0)\|_{C^l(\overline B_R)}\ge\eps\qquad\forall\,j\in\na .
\]
Applying Arzel\`a--Ascoli and a diagonal subsequence argument with \eqref{rescompact}, we obtain a subsequence converging in $C^\infty_{\rm loc}(\rn)$. By \eqref{identified}, it converges to $\mathcal U-\mathcal U(0)$ in $C^l(\overline B_R)$, a contradiction.
\end{proof}

\begin{lem}[The derivative and oscillation of the correction]\label{sign}
Under the hypotheses of Lemma~\ref{compact},
\begin{equation}\label{signedcenter}
 \lim_{\eta\downarrow0}\eta^{-2}\partial_y w_\eta(0)
 =-\frac{2n(n+2)}{\omega_{n-1}}\int_{\rn}
 \frac{W_1W_2W_3\chi(W)}{|W|^{n+4}}\,dW<0 .
\end{equation}
Moreover,
\begin{equation}\label{osclimit}
 \lim_{\eta\downarrow0}\eta^{-3}\osc_{\rn}w_\eta=\osc_{B_1}\mathcal U>0 .
\end{equation}
In particular, there exists $\eta_0=\eta_0(n,\Psi)\in(0,\eta_*)$ such that
\begin{equation}\label{sharpcorr}
 c_n \eta^2\le-\partial_y w_\eta(0)\le C_n \eta^2\quad\text{and}\quad
 c_n \eta^3\le\|w_\eta\|_\infty\le C_n \eta^3\qquad\forall\,0<\eta<\eta_0 .
\end{equation}
\end{lem}
\begin{proof}
Differentiating \eqref{scaledw} in $W_2$ and applying \eqref{fullconv} at $W=0$, we obtain
\[
 \eta^{-2}\partial_y w_\eta(0)=\partial_2 E_\eta(0)
 \longrightarrow\partial_2\mathcal U(0)
 \qquad\text{as }\eta\downarrow0 .
\]
By \eqref{kernel}, for $W\ne0$,
\[
 \partial_{21}\Gamma(W)=-\frac{nW_1W_2}{\omega_{n-1}|W|^{n+2}}
 \quad\text{and}\quad
 \partial_{213}\Gamma(W)=\frac{n(n+2)W_1W_2W_3}{\omega_{n-1}|W|^{n+4}} .
\]
For $X\in B_{1/8}$ and $W\in\supp{\chi}$, \eqref{bump} implies $|X-W|\ge |W|-|X|>1/8$. Thus we may differentiate under the integral in \eqref{kernel} for $X\in B_{1/8}$. Since $\partial_{W_j}[(\partial_2\Gamma)(X-W)]=-(\partial_{2j}\Gamma)(X-W)$, two integrations by parts yield
\[
 \begin{aligned}
 \partial_2\mathcal U(0)
 &=2\int_{\rn}(\partial_2\Gamma)(-W)\,\partial_{13}\chi(W)\,dW\\
 &=-2\int_{\rn}\partial_{W_1}[(\partial_2\Gamma)(-W)]\,\partial_3\chi(W)\,dW
 =2\int_{\rn}(\partial_{21}\Gamma)(-W)\,\partial_3\chi(W)\,dW\\
 &=-2\int_{\rn}\partial_{W_3}[(\partial_{21}\Gamma)(-W)]\,\chi(W)\,dW
 =2\int_{\rn}(\partial_{213}\Gamma)(-W)\,\chi(W)\,dW .
 \end{aligned}
\]
By the oddness of $\partial_{213}\Gamma$,
\[
 \partial_2\mathcal U(0)=-2\int_{\rn}(\partial_{213}\Gamma)(W)\chi(W)\,dW
 =-\frac{2n(n+2)}{\omega_{n-1}}\int_{\rn}\frac{W_1W_2W_3\chi(W)}{|W|^{n+4}}\,dW .
\]
Since $\chi\ge0$, $\chi\not\equiv0$, and $W_1W_2W_3>0$ on $\supp{\chi}$ by \eqref{bump}, \eqref{signedcenter} follows. In particular, $\mathcal U$ is nonconstant on $B_1$. Furthermore, by \eqref{oscequal}, \eqref{scaledw}, and \eqref{fullconv},
\[
 \eta^{-3}\osc_{\rn}w_\eta=\eta^{-3}\osc_{B_\eta}w_\eta=\osc_{B_1}E_\eta\longrightarrow\osc_{B_1}\mathcal U
 \qquad\text{as }\eta\downarrow0 .
\]

Since $w_\eta$ is continuous and $\int_{B_1}w_\eta=0$, we have $\inf_{\rn}w_\eta\le0\le\sup_{\rn}w_\eta$. Hence $\tfrac12\osc_{\rn}w_\eta\le\|w_\eta\|_\infty\le\osc_{\rn}w_\eta$. By \eqref{signedcenter} and \eqref{osclimit}, $-\eta^{-2}\partial_yw_\eta(0)$ and $\eta^{-3}\osc_{\rn}w_\eta$ have positive limits depending only on $n$. Choose $\eta_0\in(0,\eta_*)$ so that for $0<\eta<\eta_0$ each quantity lies between one half and twice its limit. This proves \eqref{sharpcorr}.
\end{proof}

\begin{prop}\label{change}
Let $\Psi\in C^\infty(\rn)$ satisfy \eqref{base}. Then there exist $f,w\in C^\infty(\rn)$ and $0<\tau_*<1/4$ such that
\[
 \|f-\Psi\|_\infty\le1\quad\text{and}\quad f=\Psi\ \text{on }B_{\tau_*}\cup(\rn\setminus B_{1/2}).
\]
Moreover,
\begin{equation}\label{uniformpert}
 \tfrac12 D^2\Psi\le D^2f\le\tfrac32 D^2\Psi\quad\text{and}\quad
 L_f(Q+w)=0\qquad\text{in }\rn .
\end{equation}
Furthermore,
\begin{equation}\label{centerchange}
 \|w\|_\infty\le C_n\quad\text{and}\quad \partial_y w(0)\le-c_{n,\Psi} .
\end{equation}
\end{prop}
\begin{proof}
Let $\eta_0(n,\Psi)$ be as in Lemma~\ref{sign}. Put
\[
 \eta:=\min\{\eta_0(n,\Psi)/2,\|\chi\|_\infty^{-1/3}\},\quad f:=f_\eta,\quad w:=w_\eta,\quad\text{and}\quad \tau_*:=\eta/4 .
\]
By \eqref{bump} and \eqref{pert}, $\|f-\Psi\|_\infty\le\eta^3\|\chi\|_\infty\le1$ and $f=\Psi$ on $B_{\eta/4}\cup(\rn\setminus B_{\eta/2})$. Since $\eta<\eta_*$, \eqref{smallpert} and \eqref{correcteq} yield \eqref{uniformpert}, and \eqref{sharpcorr} yields \eqref{centerchange} with $c_{n,\Psi}:=c_n\eta^2$.
\end{proof}

\section{Normalization and proofs of Theorems~\ref{main} and~\ref{everybeta}}\label{sec:proofs}
We normalize the sublevel sets by diagonal matrices, since a diagonal matrix $A$ maps the $y$-axis to itself and satisfies $Q(AX)=A_{1,1}A_{3,3}Q(X)$.

\begin{lem}\label{diaglemma}
Let $K\subset\rn$ be open, convex, and invariant under each change of sign of a coordinate. Suppose $B_r\subset K\subset B_R$ for some $0<r<R$. Then there is a positive diagonal matrix $A$ such that
\begin{equation}\label{diagbound}
 B_1\subset A^{-1}K\subset B_{\sqrt n},\quad
 \frac r{\sqrt n}I_n\le A\le RI_n,\quad\text{and}\quad r^n\le\det A\le R^n .
\end{equation}
If, in addition,
\begin{equation}\label{rotation}
 (x,y,z)\in K\quad\Longleftrightarrow\quad(x,y,|z|,0,\ldots,0)\in K
 \qquad\forall\,(x,y,z)\in\rn ,
\end{equation}
then there exists a positive diagonal matrix $A$ such that
\begin{equation}\label{lift}
 B_1\subset A^{-1}K\subset B_{\sqrt3},\quad (r/\sqrt3)I_n\le A\le RI_n,\quad\text{and}\quad
 (r/\sqrt3)^n\le\det A\le R^n .
\end{equation}
\end{lem}
\begin{proof}
For $|\nu|=1$ put $H_K(\nu):=\sup_{X\in K}\langle X,\nu\rangle$. For $d=(d_1,\ldots,d_n)\in[0,\infty)^n$ put $A(d):=\operatorname{diag}(\sqrt{d_1},\ldots,\sqrt{d_n})$. Since $B_r\subset K$, we have $H_K(\nu)\ge r>0$. Also $\sup_{|X|\le1}\langle A(d)X,\nu\rangle=|A(d)\nu|$. Thus separation of a point outside $\overline K$ from $\overline K$ gives
\begin{equation}\label{admissible}
 A(d)\overline B_1\subset\overline K
 \quad\Longleftrightarrow\quad
 \sum_{k=1}^n d_k\nu_k^2\le H_K(\nu)^2\qquad\forall\,|\nu|=1 .
\end{equation}
The vectors satisfying \eqref{admissible} form a closed convex subset of $[0,R^2]^n$ containing $(r^2,\ldots,r^2)$. Let $d^*$ maximize $\prod_{k=1}^n d_k$ on this set. Put $A:=A(d^*)$. By maximality and $d_k^*\le R^2$,
\[
 r^{2n}\le\prod_{k=1}^n d_k^*=(\det A)^2\le R^{2n}\quad\text{and}\quad 0<A\le RI_n .
\] Since $K$ is open and convex, $\operatorname{int}\overline K=K$. Taking interiors in \eqref{admissible} gives $AB_1\subset K$.

For $X\in K$ the sign changes of $X$ belong to $K$. Thus
\[
 H_K(\nu)\ge\sum_{k=1}^n|X_k\nu_k|\ge\left(\sum_{k=1}^n X_k^2\nu_k^2\right)^{1/2}\qquad\forall\,|\nu|=1 .
\]
Consequently $(X_1^2,\ldots,X_n^2)$ satisfies \eqref{admissible}. By convexity, so does $(1-t)d^*+t(X_1^2,\ldots,X_n^2)$ for $0\le t\le1$. Since $(1-t)d_k^*+tX_k^2\ge(1-t)d_k^*>0$ for $0\le t<1$, maximality of the product gives
\[
 0\ge\left.\frac{d}{dt}\sum_{k=1}^n\log((1-t)d_k^*+tX_k^2)\right|_{t=0^+}
 =\sum_{k=1}^n\frac{X_k^2}{d_k^*}-n=|A^{-1}X|^2-n .
\]
Since $A^{-1}K$ is open, $A^{-1}K\subset B_{\sqrt n}$. Moreover, $B_r\subset K\subset AB_{\sqrt n}$ implies $t/\sqrt{d_k^*}=|A^{-1}(te_k)|<\sqrt n$ for $0<t<r$ and $1\le k\le n$. Letting $t\uparrow r$ gives the lower bound on $A$ in \eqref{diagbound}.

Assume now that \eqref{rotation} holds. For $s>0$ write $B_s^3:=\{Y\in\re^3:|Y|<s\}$ and put
\[
 \widehat K:=\{(x,y,t)\in\re^3:(x,y,t,0,\ldots,0)\in K\}.
\]
Since $K$ is open, convex, and invariant under each change of sign of a coordinate, so is $\widehat K$. Moreover, $B_r\subset K\subset B_R$ implies $B_r^3\subset\widehat K\subset B_R^3$. Applying \eqref{diagbound} to $\widehat K$ in dimension three, we obtain $\widehat A=\operatorname{diag}(a_1,a_2,a_3)$ such that
\[
 B_1^3\subset\widehat A^{-1}\widehat K\subset B_{\sqrt3}^3
 \quad\text{and}\quad (r/\sqrt3)I_3\le\widehat A\le RI_3 .
\]
Put $A:=\operatorname{diag}(a_1,a_2,a_3 I_{n-2})$. Since $a_3>0$, \eqref{rotation} and the definition of $\widehat K$ give
\[
 \begin{aligned}
 (x,y,z)\in A^{-1}K
 &\iff (a_1x,a_2y,a_3z)\in K\\
 &\iff (a_1x,a_2y,a_3|z|)\in\widehat K\\
 &\iff (x,y,|z|)\in\widehat A^{-1}\widehat K .
 \end{aligned}
\]
Since $|(x,y,z)|=|(x,y,|z|)|$, we have $B_1\subset A^{-1}K\subset B_{\sqrt3}$. Finally, $r/\sqrt3\le a_k\le R$ for $1\le k\le3$ and $\det A=a_1a_2a_3^{n-2}$ imply the bounds on $A$ and $\det A$ in \eqref{lift}.
\end{proof}

\begin{proof}[Proof of Theorems~\ref{main} and~\ref{everybeta}]
For Theorem~\ref{main} put $\beta:=1$. For Theorem~\ref{everybeta} fix $\beta$ as in \eqref{betarange}.

\medskip\noindent\textit{Choice of the exponents.}\enspace
Let $m\in\{1,2\}$ with $2m\le n$ denote the number of coordinate pairs to which we apply Lemma~\ref{pairlemma}. For $0<\rho\le1/4$ take $a_\rho,b_\rho$ as in \eqref{pairpowers}.
For $T>0$ define the diagonal map $R_{T,\rho,m}:\rn\to\rn$ by
\[
 (R_{T,\rho,m}X)_{2k-1}:=T^{a_\rho}X_{2k-1}\quad\text{and}\quad
 (R_{T,\rho,m}X)_{2k}:=T^{b_\rho}X_{2k}\qquad\forall\,1\le k\le m ,
\]
and $(R_{T,\rho,m}X)_k:=\sqrt T\,X_k$ for $2m<k\le n$. By \eqref{pairpowers} and \eqref{proddef},
\begin{equation}\label{betascale}
 \det R_{T,\rho,m}=T^{m(a_\rho+b_\rho)+(n-2m)/2}=T^{n/2}
 \quad\text{and}\quad Q(R_{T,\rho,m}X)=T^qQ(X),
\end{equation}
where $q:=a_\rho+1/2$ if $m=1$ and $q:=2a_\rho$ if $m=2$. Indeed, the third coordinate scales by $\sqrt T$ when $m=1$ and by $T^{a_\rho}$ when $m=2$.

By \eqref{betascale}, $T^{-q}Q\circ R_{T,\rho,m}=Q$, so the factor $T^{-q}$ keeps $Q$ fixed. For any $v:\rn\to\re$, replacing $v$ by $T^{-q}v\circ R_{T,\rho,m}$ and two distinct points on the $y$-axis by their images under $R_{T,\rho,m}^{-1}$ multiplies the $\beta$-H\"older quotient by
\[
 \frac{T^{-q}}{(T^{-b_\rho})^\beta}=T^{b_\rho\beta-q}.
\]
This factor tends to infinity as $T\to\infty$ precisely when
\[
 \beta>\frac{q}{b_\rho}=
 \begin{cases}
 (1+3\rho)/2&\text{if }m=1,\\
 2\rho&\text{if }m=2 .
 \end{cases}
\]
For $n=3$, $2m\le n$ forces $m=1$, so we need $\beta>1/2$. For $n\ge4$, we can take $m=2$ and choose $0<\rho<\beta/2$ for every $0<\beta\le1$. Accordingly, put
\begin{equation}\label{choices}
 (m,\rho):=
 \begin{cases}
 (1,1/5)&\text{in Theorem~\ref{main}},\\
 (1,(2\beta-1)/6)&\text{in Theorem~\ref{everybeta} for }n=3,\\
 (2,\beta/4)&\text{in Theorem~\ref{everybeta} for }n\ge4 .
 \end{cases}
\end{equation}
By \eqref{pairpowers} and \eqref{choices},
\begin{equation}\label{positivepower}
 b_\rho\beta-q=
 \begin{cases}
 1/6&\text{in Theorem~\ref{main}},\\
 b_\rho(2\beta-1)/4&\text{in Theorem~\ref{everybeta} for }n=3,\\
 b_\rho\beta/2&\text{in Theorem~\ref{everybeta} for }n\ge4
 \end{cases}
 \quad>0 .
\end{equation}

By \eqref{choices}, $0<\rho\le1/4$ and $2m\le n$. Define
\begin{equation}\label{productbeta}
 \Psi(X):=\sum_{k=1}^m P^{(\rho)}(X_{2k-1},X_{2k})+\tfrac12\sum_{k=2m+1}^n X_k^2
 \qquad\forall\,X\in\rn ,
\end{equation}
where an empty sum is zero. By \eqref{pairhess} and evenness in each variable, $\Psi(0)=0$, $\nabla\Psi(0)=0$, $D^2\Psi>0$, and $D^2\Psi(0)=I_n$. The first and third coordinates belong to different diagonal blocks of $D^2\Psi$. Hence
\begin{equation}\label{productdet}
 ((D^2\Psi)^{-1})_{1,3}=0\quad\text{and}\quad
 \delta^m\le g_\Psi(X)=\prod_{k=1}^m\det D^2P^{(\rho)}(X_{2k-1},X_{2k})\le\delta^{-m} .
\end{equation}

Thus $\Psi$ satisfies \eqref{base}. Let $f,w$ and $\tau_*$ be as in Proposition~\ref{change}. Since $0<M\le N$ implies $\det M\le\det N$ for symmetric matrices, \eqref{productdet}, \eqref{uniformpert}, and \eqref{centerchange} yield
\begin{equation}\label{betacorrect}
 D^2 f>0,\quad 2^{-n}\delta^m\le g_f\le(3/2)^n\delta^{-m},\quad L_f(Q+w)=0,\quad\text{and}\quad
 \partial_y w(0)<0 .
\end{equation}
Since $f=\Psi$ on $B_{\tau_*}$, we have $f(0)=0$ and $\nabla f(0)=0$. For Theorem~\ref{main}, $(m,\rho)=(1,1/5)$, so $\Psi$ in \eqref{productbeta} depends only on $n$. Hence the constants in \eqref{centerchange} depend only on $n$.

\medskip\noindent\textit{Normalization of the sublevel sets.}\enspace
Put $K_T:=\{X\in\rn:f(R_{T,\rho,m}X)<T\}$. Since $f=\Psi$ outside $B_1$,
\begin{equation}\label{symsection}
 K_T=\{X\in\rn:\Psi(R_{T,\rho,m}X)<T\}
 \qquad\forall\,T>\max_{\overline B_1}\max\{f,\Psi\}.
\end{equation}
Indeed, both sublevel sets contain $R_{T,\rho,m}^{-1}\overline B_1$ and agree outside it. Thus \eqref{productbeta} and the evenness of $P^{(\rho)}$ imply that $K_T$ is invariant under each change of sign of a coordinate. Put
\[
 T_0:=16+\max_{\overline B_1}\max\{f,\Psi\},\quad r_n:=1/(8n),\quad\text{and}\quad R_n:=3\sqrt n .
\]
We claim that
\begin{equation}\label{betageom}
 B_{r_n}\subset K_T\subset B_{R_n}\qquad\forall\,T\ge T_0 .
\end{equation}
Indeed, since $pa_\rho=\gamma b_\rho=1$ and $2m\le4$, \eqref{pairgrowth} and \eqref{productbeta} yield
\begin{equation}\label{uniformgrowth}
 \begin{aligned}
 T^{-1}\Psi(R_{T,\rho,m}X)&\ge
 \sum_{k=1}^m\left(\tfrac\rho4|X_{2k-1}|^p+\tfrac12|X_{2k}|^\gamma\right)
 +\tfrac12\sum_{k=2m+1}^n X_k^2-\tfrac4T\\
 \text{and}\qquad T^{-1}\Psi(R_{T,\rho,m}X)&\le
 \sum_{k=1}^m\left(2\rho|X_{2k-1}|^p+2|X_{2k}|^\gamma\right)
 +\tfrac12\sum_{k=2m+1}^n X_k^2+\tfrac4T .
 \end{aligned}
\end{equation}
If $|X|\le r_n$ and $T\ge T_0$, then $p,\gamma>1$ and \eqref{uniformgrowth} give
\[
 T^{-1}\Psi(R_{T,\rho,m}X)\le2\sum_{k=1}^n|X_k|+4/T\le2nr_n+1/4=1/2 .
\]
Thus $B_{r_n}\subset K_T$ by \eqref{symsection}. Conversely, if $X\in K_T$ and $T\ge T_0$, each nonnegative summand in the lower bound in \eqref{uniformgrowth} is less than $1+4/T\le5/4$ by \eqref{symsection}. Since $2^t/t$ is increasing for $t\ge4$, taking $t=1/\rho$ gives
\[
 \tfrac\rho4\,2^p=\frac{2^{1/\rho}}{2(1/\rho)}\ge\frac{2^4}{2\cdot4}=2 .
\]
Hence $|X_{2k-1}|<2$ and $|X_{2k}|<(5/2)^{1/\gamma}<5/2$ for $1\le k\le m$. Also $|X_k|<\sqrt{5/2}$ for $2m<k\le n$. Thus $|X|<3\sqrt n$, proving \eqref{betageom}.

For $j\in\na$ put $T_j:=2^jT_0$. Since $f$ is continuous and convex by Proposition~\ref{change} and \eqref{betacorrect}, $K_{T_j}$ is open and convex. By \eqref{symsection} and \eqref{betageom}, Lemma~\ref{diaglemma} applies with $K=K_{T_j}$, $r=r_n$, and $R=R_n$. When $m=1$, \eqref{productbeta} gives
\[
 \Psi(R_{T_j,\rho,m}X)=P^{(\rho)}(T_j^{a_\rho}x,T_j^{b_\rho}y)+T_j|z|^2/2 ,
\]
so \eqref{symsection} implies \eqref{rotation} for $K_{T_j}$. Put $N:=3$ if $m=1$ and $N:=n$ if $m=2$. Applying \eqref{lift} for $m=1$ and \eqref{diagbound} for $m=2$, we obtain positive diagonal matrices $A_j$ with
\begin{equation}\label{betadiag}
 B_1\subset A_j^{-1}K_{T_j}\subset B_{\sqrt N},\quad
 \frac{r_n}{\sqrt n}I_n\le A_j\le R_n I_n,\quad\text{and}\quad
 (r_n/\sqrt n)^n\le\det A_j\le R_n^n .
\end{equation}

\medskip\noindent\textit{Construction of the sequences.}\enspace
Put $M_j:=R_{T_j,\rho,m}A_j$ and $h_j:=(A_j)_{1,1}(A_j)_{3,3}$. By \eqref{proddef} and \eqref{betadiag},
\begin{equation}\label{qfactor}
 Q(A_jX)=h_jQ(X)\quad\text{and}\quad r_n^2/n\le h_j\le R_n^2 .
\end{equation}
Define
\begin{equation}\label{betasequence}
 \f_j:=T_j^{-1}f\circ M_j\quad\text{and}\quad
 u_j:=\frac{(Q+w)\circ M_j}{h_jT_j^q}=Q+\frac{w\circ M_j}{h_jT_j^q},
\end{equation}
where the second expression for $u_j$ follows from \eqref{betascale} and \eqref{qfactor}. Both functions are smooth on $\rn$. Since $f(0)=0$ and $\nabla f(0)=0$, \eqref{betasequence} gives \eqref{normal}. Thus $S_{j,1}=\{X\in\rn:f(M_jX)<T_j\}=A_j^{-1}K_{T_j}$. Differentiating \eqref{betasequence} twice yields
\begin{equation}\label{bothhessians}
 D^2\f_j=T_j^{-1}M_j^{\mathsf T}(D^2f\circ M_j)M_j>0
 \quad\text{and}\quad
 D^2u_j=\frac{M_j^{\mathsf T}(D^2(Q+w)\circ M_j)M_j}{h_jT_j^q}.
\end{equation}
Hence $\f_j$ is strictly convex. Since $\det M_j=T_j^{n/2}\det A_j$ by \eqref{betascale},
\begin{equation}\label{pulldensity}
 g_{\f_j}=T_j^{-n}(\det M_j)^2(g_f\circ M_j)=(\det A_j)^2(g_f\circ M_j).
\end{equation}
Consequently, \eqref{betacorrect} and \eqref{betadiag} imply
\begin{equation}\label{normalizeddensity}
 2^{-n}(r_n/\sqrt n)^{2n}\delta^m\le g_{\f_j}\le(3/2)^nR_n^{2n}\delta^{-m}.
\end{equation}
For Theorem~\ref{main} take $\lambda_n:=2^{-n}(r_n/\sqrt n)^{2n}\delta$ and $\Lambda_n:=(3/2)^nR_n^{2n}/\delta$, since \eqref{choices} gives $m=1$, $\rho=1/5$, and $\delta=10^{-5/3}$. For Theorem~\ref{everybeta}, $\delta=(\rho/2)^{2/\gamma}\ge(\rho/2)^2$ and \eqref{choices} yield
\[
 \delta^m\ge(\rho/2)^{2m}=
 \begin{cases}
 (2\beta-1)^2/12^2&\text{if }n=3,\\
 \beta^4/8^4&\text{if }n\ge4 .
 \end{cases}
\]
Substitution in \eqref{normalizeddensity} proves \eqref{densitybeta} with constants depending only on $n$.

The identities in \eqref{bothhessians} imply
\[
 (D^2\f_j)^{-1}D^2u_j=\frac{T_j^{1-q}}{h_j}M_j^{-1}
 \Big(\big((D^2f)^{-1}D^2(Q+w)\big)\circ M_j\Big)M_j .
\]
Since the trace is invariant under conjugation, \eqref{newP}, \eqref{pulldensity}, and \eqref{betacorrect} yield
\[
 L_{\f_j}u_j=\frac{T_j^{1-q}}{h_j}(\det A_j)^2(L_f(Q+w))\circ M_j=0 .
\]
Together with \eqref{normalizeddensity} this proves \eqref{equation}. Since $\partial_y Q\equiv0$ by \eqref{proddef} and $M_je_2=T_j^{b_\rho}(A_j)_{2,2}e_2$, \eqref{betasequence} and \eqref{betacorrect} imply
\begin{equation}\label{rates}
 \|u_j-Q\|_{L^\infty(\rn)}\le\frac{\|w\|_\infty}{h_jT_j^q}
 \quad\text{and}\quad
 \partial_yu_j(0)=T_j^{b_\rho-q}\frac{(A_j)_{2,2}}{h_j}\partial_yw(0)<0 .
\end{equation}
Thus $u_j$ is nonconstant on $S_{j,1}\supset B_1$, proving \eqref{sandwich} and \eqref{betanorm} by \eqref{betadiag}. Moreover, $2|Q(X)|\le|X|^2<N$ on $S_{j,1}\subset B_{\sqrt N}$ by \eqref{proddef}. Writing $u_j=Q+(u_j-Q)$ and applying \eqref{rates} and \eqref{qfactor}, we obtain
\begin{equation}\label{betaosc}
 0<\osc_{S_{j,1}}u_j\le\osc_{S_{j,1}}Q+2\|u_j-Q\|_\infty
 \le N+\frac{2n\|w\|_\infty}{r_n^2T_j^q}.
\end{equation}

For Theorem~\ref{main}, $N=3$, $q=a_{1/5}+1/2=2/3$, and $b_\rho-q=1/6$ by \eqref{pairpowers}, \eqref{choices}, and \eqref{positivepower}. Hence \eqref{centerchange}, \eqref{betadiag}, \eqref{qfactor}, and \eqref{rates} give
\[
 \|u_j-Q\|_{L^\infty(\rn)}\le C_nT_j^{-2/3}
 \quad\text{and}\quad \partial_yu_j(0)\le-c_nT_j^{1/6}.
\]
For $0<\theta<1$, $0\in S_{j,\theta}$ by \eqref{normal}. Thus $\|\nabla u_j\|_{L^\infty(S_{j,\theta})}\ge|\partial_yu_j(0)|$ by continuity. By \eqref{betaosc},
\[
 \frac{\|\nabla u_j\|_{L^\infty(S_{j,\theta})}}{\osc_{S_{j,1}}u_j}
 \ge\frac{c_nT_j^{1/6}}{3+2C_nT_j^{-2/3}}\ge\frac{c_nT_j^{1/6}}{3+2C_n}
 \longrightarrow\infty\qquad\text{as }j\to\infty .
\]

For Theorem~\ref{everybeta}, fix $0<\theta<1$ and $r>0$. Since $\partial_yw(0)<0$ by \eqref{betacorrect}, the definition of the derivative yields $t_*>0$ such that
\[
 |w(t_*e_2)-w(0)|\ge t_*|\partial_yw(0)|/2>0 .
\]
Put $Y_j:=M_j^{-1}(t_*e_2)$. By \eqref{betadiag} and \eqref{betasequence},
\[
 \begin{aligned}
 |Y_j|&=\frac{t_*T_j^{-b_\rho}}{(A_j)_{2,2}}\le\frac{\sqrt n}{r_n}t_*T_j^{-b_\rho}\longrightarrow0\\
 \text{and}\qquad \f_j(Y_j)&=T_j^{-1}f(t_*e_2)\longrightarrow0
 \end{aligned}
 \qquad\text{as }j\to\infty .
\]
Hence $0,Y_j\in S_{j,\theta}\cap B_r$ for all sufficiently large $j$. Since $Q(t_*e_2)=Q(0)=0$, \eqref{betasequence}, \eqref{betadiag}, and \eqref{qfactor} imply
\[
 \begin{aligned}
 {[u_j]_{C^{0,\beta}(S_{j,\theta}\cap B_r)}}
 &\ge\frac{|u_j(Y_j)-u_j(0)|}{|Y_j|^\beta}
 =\left(\frac{(A_j)_{2,2}}{t_*}\right)^\beta
 \frac{|w(t_*e_2)-w(0)|}{h_j}T_j^{b_\rho\beta-q}\\
 &\ge\left(\frac{r_n}{\sqrt n\,t_*}\right)^\beta
 \frac{|w(t_*e_2)-w(0)|}{R_n^2}T_j^{b_\rho\beta-q}.
 \end{aligned}
\]
The coefficient of $T_j^{b_\rho\beta-q}$ in the lower bound is positive and independent of $j$. Together with \eqref{positivepower} and \eqref{betaosc}, this proves \eqref{betafail}.
\end{proof}

\end{document}